\documentclass{article}

\usepackage[T1]{fontenc}
\usepackage{lmodern}
\usepackage{amsmath, amssymb, amsthm}
\usepackage{mathrsfs}
\usepackage{graphicx}        
\usepackage{fancyhdr}
\usepackage{xcolor}         
\usepackage{geometry}
\usepackage{subcaption}
\usepackage{float}
\usepackage{placeins}
\usepackage{needspace}
\usepackage[font=small]{caption}
\usepackage{booktabs}
\usepackage{tabularx}
\usepackage{array}
\usepackage[colorlinks=true, citecolor=blue, linkcolor=blue, urlcolor=blue]{hyperref}
\hypersetup{hypertexnames=false} 
\usepackage{cleveref}
\numberwithin{equation}{section}           
\title{When Adams Methods Meet Randomization: Higher-Order Convergence and Strong Probabilistic Stability}
\author{Pengcheng Zhu\thanks{School of Mathematics and Statistics, Wuhan University, Wuhan 430072, China. Email: \texttt{pengchengzhu@whu.edu.cn}.} 
\and
Jiwei Zhang\thanks{School of Mathematics and Statistics, Hubei Key Laboratory of Computational Science, Wuhan University, Wuhan 430072, China. Email: \texttt{jiweizhang@whu.edu.cn}.}
\and 
Xiaojie Wang\thanks{Corresponding author. School of Mathematics and Statistics, HNP-LAMA, Central South University, Changsha, 410083, Hunan, China. Email: \texttt{x.j.wang7@csu.edu.cn}.}} 
\date{}

\newcolumntype{Y}{>{\raggedright\arraybackslash}X}
\newcolumntype{C}[1]{>{\centering\arraybackslash}p{#1}}
\newcolumntype{L}[1]{>{\raggedright\arraybackslash}p{#1}}
\newtheorem{theorem}{Theorem}[section]
\newtheorem{lemma}[theorem]{Lemma}
\newtheorem{proposition}[theorem]{Proposition}
\newtheorem{corollary}[theorem]{Corollary}
\newtheorem{assumption}{Assumption}[section]
\theoremstyle{definition}
\newtheorem{definition}[theorem]{Definition}
\theoremstyle{plain}

\begin{document}
	\maketitle
	
\begin{abstract}
Randomization has emerged as a powerful tool to enhance the convergence order of numerical methods for various differential equations with low regularity. In this paper, we present, to the best of our knowledge, the first systematic framework for the construction and unified convergence analysis of explicit and implicit randomized multi-step methods for ordinary differential equations (ODEs). By randomizing the interpolation errors associated with the Adams--Bashforth and Adams--Moulton formulas, we develop explicit and implicit randomized schemes with arbitrary interpolation orders. We establish rigorous convergence results for both explicit and implicit schemes, showing that their convergence orders exceed those of the corresponding deterministic Adams methods by one half under the same temporal regularity assumptions. Furthermore, we identify several implicit randomized methods that are uniformly pathwise A-stable and mean-square L-stable. Numerical experiments are conducted to corroborate the theoretical findings.
\end{abstract}

\begingroup
\par
\endgroup

\section{Introduction}
In this paper, we are concerned with high-order randomized methods for solving the initial value problem
\begin{equation}
    \label{eq:IVP}
    \begin{cases}
    y'(t)=f(t,y(t)), & t\in[\hat t,\hat T],\\[2pt]
    y(\hat t)=y_0,
    \end{cases}
\end{equation}
where \(-\infty<\hat t<\hat T<\infty\), \(d\in\mathbb N\), \(y_0\in\mathbb R^d\), and the vector field
\(f:\mathbb R\times\mathbb R^d\to\mathbb R^d\) is continuous.
The convergence rates of classical numerical methods for \eqref{eq:IVP} depend on the temporal regularity of the problem. For \eqref{eq:IVP} with limited regularity, even a method of high order suffers from a substantial order reduction. Under the same regularity assumptions, randomization offers a novel approach to improve the convergence rate in the low regularity regime. Early randomized algorithms for initial value problems were introduced in \cite{Stengle1990,Stengle1995}, and their convergence properties have been studied in various settings. Two representative randomized methods are the randomized Euler and RK2 methods \cite{KruseWu2017}:
\begin{equation}
\label{eq:randomized_Euler_RK2}
\begin{aligned}
&\text{Randomized Euler:}\quad
y_{n+1}=y_n+h f(t_n^\tau,y_n),\\
&\text{Randomized RK2:}\quad
y_{n+1}=y_n+h f(t_n^\tau,y_n^\tau),\qquad
y_n^\tau:=y_n+\tau_{n+1}h f(t_n,y_n),
\end{aligned}
\end{equation}
where \(h>0\) is the step size, \(t_n^\tau:=t_n+\tau_{n+1}h\), and \((\tau_j)_{j\ge1}\) is an independent sequence with \(\tau_j\sim\mathcal U(0,1)\). In the case \(f\) is \(\gamma\)-H\"older continuous ($\gamma \in (0, 1]$) in time and Lipschitz continuous in the state variable, the traditional methods can only admit order $\gamma$. Instead, the randomized Euler enjoys an improved order \(\min\{\gamma+\frac12,1\}\), whereas the randomized RK2 method has an even better order \(\gamma+\frac12\) \cite{Kacewicz2006,HeinrichMilla2008,JentzenNeuenkirch2009,KruseWu2017,BochacikEtAl2021}. Both methods achieve an additional $\tfrac12$-order improvement in the case of small H\"older exponents. 

However, developing a general framework for randomized methods of arbitrarily high order is non-trivial. Heinrich and Milla \cite{HeinrichMilla2008} introduced the Taylor Monte Carlo method and Daun \cite{Daun2011} proposed a derivative-free approach. The former relies on various derivatives of \(f\), while the latter constructs randomized methods from deterministic local approximations. Even to attain order \(2.5\), their approaches lead to rather involved formulas (see, e.g., \eqref{eq:RTaylor_2.5} and \eqref{eq:free_Daun_2.5} below).

Unlike one-step methods, linear multi-step methods leverage information from previous time steps to achieve higher-order accuracy without requiring additional evaluations of the underlying vector field at every step. This feature is particularly advantageous when evaluating the vector field is computationally expensive \cite{HairerNorsettWanner1993}.
An interesting question thus arises:
%
%Can the idea of randomization be combined with the pathwise Taylor expansion to design higher-order randomized schemes for RODEs?
%
\begin{quote}
\emph{Can one develop a general framework to construct randomized multi-step methods of arbitrarily high order for the considered initial value problem?}
\end{quote}

In this work, we answer this question in the affirmative. Specifically, we develop the high-order randomized quadrature formulas \eqref{eq:RAB_Residual_func} and \eqref{eq:RAM_Residual_func}. These formulas combine exact integration of the Adams extrapolation or interpolation polynomial with a randomized correction obtained by sampling the difference between the integrand and this polynomial. Using the same polynomial to predict the solution at the random node, we construct two families of randomized Adams methods, including the explicit \(s\)-RAB-AB family \eqref{eq:RAB_AB_form} and the implicit \(s\)-RAM-AM family \eqref{eq:RAM_AM_form}, where \(s\in\mathbb N\) denotes the number of interpolation nodes.

For any \( p \in [1, \infty)\), we establish pathwise uniform \(L^p(\Omega)\)-convergence of the proposed \(s\)-RAB-AB and \(s\)-RAM-AM methods under both Sobolev and H\"older regularity conditions (see Theorems~\ref{thm:conver_RAB}, \ref{thm:conver_RAM} and \ref{thm:Holder_multistep}), with an order \(\tfrac12\) improvement over the corresponding deterministic counterparts under the same regularity assumptions. 
%As shown in Theorems~\ref{thm:conver_RAB}, \ref{thm:conver_RAM} and \ref{thm:Holder_multistep}, under both Sobolev and H\"older regularity conditions, the error estimates control the maximum error over the time grid. 
%
%The analysis combines Adams interpolation estimates with the martingale structure of the centered quadrature errors studied in Theorem~\ref{the:Random_int}.
Such an improvement is attributed to the martingale structure of the centered quadrature errors, which promises the higher-order randomized quadrature error obtained in Theorem~\ref{the:Random_int}.
To the best of our knowledge, this is the first paper to provide a systematic construction and a unified convergence analysis of explicit and implicit randomized Adams methods.

When solving stiff problems, stringent stability requirements are imposed on numerical methods, making implicit schemes with favorable stability properties, such as A-stability and L-stability, particularly desirable.
Indeed, mean-square and asymptotic stability, originally studied for numerical schemes with random effects
\cite{Higham2000AStability,Higham2000Theta}, have been extensively
studied for randomized methods \cite{EisenmannEtAl2019,BochacikEtAl2021,BochacikPrzybylowicz2022,Bochacik2023,BochacikPrzybylowiczStepien2025}.
As revealed in \cite{BochacikPrzybylowiczStepien2025}, the randomized implicit RK2 scheme is asymptotically A-stable and
A-stable in probability, but not mean-square A-stable. 
In fact, an implicit formulation alone, such as the \(s\)-RAM-AM family \eqref{eq:RAM_AM_form}, does not ensure mean-square A-stability.
%and modifications introduced for stability must preserve the cancellation of the randomized quadrature errors.
%
%Within the randomized Adams framework, we therefore ask the following question:
%\begin{quote}
%\emph{Can one develop Adams type randomized schemes with uniform pathwise A-stability or mean-square L-stability?}
%\end{quote}

As the second contribution of this paper, we identify implicit randomized methods with strong stability properties. More accurately, we add a weighted Adams--Moulton residual to the predictor of the \(s\)-RAM-AM schemes and propose an extended family of implicit randomized methods \eqref{eq:RAM_damped_form}, which coincides with the \(s\)-RAM-AM scheme \eqref{eq:RAM_AM_form} when $\mu \equiv 0$. Enhanced convergence rates with the half-order gain are derived in Theorems~\ref{thm:conver_RAM} and \ref{thm:Holder_multistep}. In the case of two interpolation nodes (\(s=2\)), we establish uniform pathwise A-stability for a class of \(\mu\)-RAM2 schemes \eqref{eq:mu-RAM2}, where \(\mu\) denotes the weight on the Adams--Moulton residual and may depend on the random variable used in the scheme. This class includes RF-RAM2 \eqref{eq:RF_RAM2_scheme} and the mean-square L-stable method L-RAM2 \eqref{eq:L_RAM2_scheme}. For \(s=1\), the repeated-factor scheme RF-RAM1 \eqref{eq:RF_RAM1_scheme} is mean-square L-stable and exhibits uniform stiff decay. Finally, we would like to mention a concurrent work \cite{EisenmannJansKrusePodhaisky2026}, where a randomized SDIRK method of order \(2.5\) in the root-mean-square sense is proposed, enjoying algebraic stability for every realization.

The remainder of the paper is organized as follows. The next section introduces randomized Adams methods based on the classical Adams formulas. Their convergence under Sobolev and H\"older regularity is established in Section~\ref{sec:convergence_analysis}. Section~\ref{sec:Probabilistic_stability} studies probabilistic stability of randomized methods and identifies some implicit ones with strong stability properties. Numerical experiments are presented in Section~\ref{sec:numerical_experiments} to confirm the theoretical findings. 

\section{Randomized Adams methods}
\label{sec:Adams_construction}
In this section we construct explicit and implicit randomized schemes based on Adams formulas. Throughout the paper, let \(|\cdot|\) denote the Euclidean norm when applied to vectors in \(\mathbb R^d\), and the usual absolute value or complex modulus when applied to scalar quantities.

\subsection{Adams--Bashforth and Adams--Moulton methods}
Let \(\mathbb{N}\) be the set of positive integers and let \(\mathbb{N}_0:=\mathbb{N}\cup\{0\}\). For \(s\in\mathbb{N}\), we denote
\[
[s]:=\{1,2,\dots,s\},\qquad [s]_0:=[s]\cup\{0\}.
\]
Also, we use \([0]:=\emptyset\), \([0]_0:=\{0\}\)
and set \(T:=\hat T-\hat t\). For a step size \(h\in(0,\min\{1,T\}]\), define
\[
N_h:=\lfloor T/h\rfloor,\qquad t_j:=\hat t+jh,\quad 0\le j\le N_h,
\]
and denote the resulting time grid by \(\pi_h:=\{t_0,t_1,\ldots,t_{N_h}\}\).
On the time grid, the initial value problem \eqref{eq:IVP} can be rewritten as
\[
y(t_{n+1})=y(t_n)+\int_{t_n}^{t_{n+1}}f(t,y(t))\,\mathrm dt.
\]
Using the change of variables \(t=t_n+\theta h\), \(\theta\in(0,1)\) gives
\begin{equation}
\label{eq:IVP_int}
y(t_{n+1})=y(t_n)+h\int_0^1f(t_n+\theta h,y(t_n+\theta h))\,\mathrm d\theta.
\end{equation}
The idea of Adams formulas is to approximate the integrand by an interpolation polynomial and then to integrate the resulting polynomial \cite{HairerNorsettWanner1993}.
Let \(\{y_n\}_{n\in[N_h]_0}\) denote the numerical approximation of \eqref{eq:IVP}, and denote \(f_n:=f(t_n,y_n)\). For $s \in \mathbb{N}$, the \(s\)-step Adams--Bashforth (AB) extrapolation formula is
\begin{equation}
\label{eq:Adams_formula}
y_{n+1}=y_n+h\sum_{j=0}^{s-1}b_j^{[s]}f_{n-j},
\end{equation}
and the \(s\)-point Adams--Moulton (AM) interpolation formula is
\begin{equation}
\label{eq:AM_formula}
y_{n+1}=y_n+h\sum_{j=-1}^{s-2}c_j^{[s]}f_{n-j},
\end{equation}
where the coefficients are given by
%\(s\) denotes the number of interpolated function values and
\begin{equation}
\label{eq:Adams_coefficient}
\begin{aligned}
b_j^{[s]}&:=\int_0^1p_j^{[s]}(\theta)\,\mathrm d\theta
:=\int_0^1\prod_{\substack{m=0\\m\neq j}}^{s-1}\frac{\theta+m}{m-j}\,\mathrm d\theta,
&&j=0,1,\dots,s-1,\\
c_j^{[s]}&:=\int_0^1q_j^{[s]}(\theta)\,\mathrm d\theta
:=\int_0^1\prod_{\substack{m=-1\\m\neq j}}^{s-2}\frac{\theta+m}{m-j}\,\mathrm d\theta,
&&j=-1,0,\dots,s-2.
\end{aligned}
\end{equation}
Here \(p_j^{[s]}\) and \(q_j^{[s]}\) are the Lagrange basis polynomials associated with the nodes \(\{-m\}_{m=0}^{s-1}\) and \(\{-m\}_{m=-1}^{s-2}\), respectively.
In particular, AM1 is the backward Euler method and AM2 is the trapezoidal rule.

\subsection{Randomized Adams methods: basic ideas and construction}
\label{subsec:RAB_RAM}
On a probability space \((\Omega,\mathcal F,\mathbb P)\), we use \(\mathbb E\) to denote expectation with respect to \(\mathbb P\) and define
\[
\|X\|_{L^p(\Omega)}:=\big(\mathbb E|X|^p\big)^{1/p},\qquad 1\le p<\infty.
\]
Let \((\tau_j)_{j\in\mathbb N}\) be independent random variables with \(\tau_j\sim\mathcal U(0,1)\), and set \(t_n^\tau:=t_n+\tau_{n+1}h\). Without loss of generality, we work on the product space
\[
\Omega=(0,1)^{\mathbb N},\qquad
\mathcal F=\mathcal B((0,1))^{\otimes\mathbb N},\qquad
\mathbb P=\mathscr L^{\otimes\mathbb N},
\]
where \(\mathscr L\) is Lebesgue measure on \((0,1)\), with coordinate maps \(\tau_j(\omega):=\omega_j\).
The numerical solutions are adapted to the filtration
\[
\mathcal F_j^\tau:=\sigma(\tau_1,\ldots,\tau_j),\quad j\in\mathbb N,
\qquad \mathcal F_0^\tau:=\{\emptyset,\Omega\}.
\]

To construct the Randomized Adams methods, we combine Adams interpolation with the randomized quadrature. For example, the AB formula admits
%For AB interpolation at \(t_n,t_{n-1},\ldots,t_{n-s+1}\), integration of the interpolation polynomial gives, for \(n\ge s-1\),
\begin{equation}
\label{eq:AB_int}
    \int_{t_n}^{t_{n+1}} f(r,y(r)) \,\mathrm dr
    =h\sum_{j=0}^{s-1}b_j^{[s]} f(t_{n-j},y(t_{n-j}))
    +\mathcal T_n^{\mathrm{AB},s},
\end{equation}
where \(\mathcal T_n^{\mathrm{AB},s}\) is the resulting residual.
%the integral of the interpolation residual. 
Further, one knows
\begin{equation}
\label{one_sample_randomized}
\int_{t_n}^{t_{n+1}}F(r)\,\mathrm dr\approx hF(t_n^\tau),
\quad
F (\cdot ) := f ( \cdot,y(\cdot))
\end{equation}
is unbiased, since \(\mathbb E[hF(t_n^\tau)]=h\int_0^1F(t_n+\theta h)\,\mathrm d\theta = \int_{t_n}^{t_{n+1}}F(r)\,\mathrm dr\).
Applying the randomized rule
\eqref{one_sample_randomized} to the residual in \eqref{eq:AB_int} yields
\begin{equation}
\label{eq:RAB_Residual_func}
\int_{t_n}^{t_{n+1}}F(r)\,\mathrm dr=h\sum_{j=0}^{s-1}b_j^{[s]}F(t_{n-j})+hF(t_n^\tau)-h\sum_{j=0}^{s-1}p_j^{[s]}(\tau_{n+1})F(t_{n-j})+\tilde{\mathcal T}_n^{\mathrm{AB},s}.
\end{equation}
In the same spirit, applying the randomized rule to the AM formula with \(n\ge\max\{s-2,0\}\) shows
\begin{equation}
\label{eq:RAM_Residual_func}
\int_{t_n}^{t_{n+1}}F(r)\,\mathrm dr=h\sum_{j=-1}^{s-2}c_j^{[s]}F(t_{n-j})+hF(t_n^\tau)-h\sum_{j=-1}^{s-2}q_j^{[s]}(\tau_{n+1})F(t_{n-j})+\tilde{\mathcal T}_n^{\mathrm{AM},s}.
\end{equation}
Here the defects \(\tilde{\mathcal T}_n^{\star,s}\), \(\star\in\{\mathrm{AB},\mathrm{AM}\}\) satisfy \(\mathbb E[\tilde{\mathcal T}_n^{\star,s}\mid\mathcal F_n^\tau]=0\). Thanks to the martingale accumulation, one can expect that the new residual \(\tilde{\mathcal T}_n^{\star,s}\) would contribute order \(1/2\) higher convergence than \(\mathcal T_n^{\star,s}\) in the mean-square sense (see Section~\ref{subsec:Random_int} for details).

To approximate \(y(t_n^\tau)\), we integrate the same interpolation polynomial from \(0\) to \(\tau_{n+1}\). Replacing the exact grid values by numerical values then yields the following two families of randomized Adams methods:
%corresponding to the AB formula \eqref{eq:Adams_formula} and the AM formula \eqref{eq:AM_formula}, respectively.
\newline

\Needspace{5\baselineskip}
\noindent\textbullet\ \textbf{Explicit \(s\)-RAB-AB scheme:}
\begin{equation}
\label{eq:RAB_AB_form}
\begin{aligned}
y_{n+1}&=y_n+hf(t_n^\tau,\hat y_n^\tau)+h\sum_{j=0}^{s-1}\bigl(b_j^{[s]}-p_j^{[s]}(\tau_{n+1})\bigr)f_{n-j},\\
\hat y_n^\tau&:=y_n+h\sum_{j=0}^{s-1}\int_0^{\tau_{n+1}}p_j^{[s]}(\theta)\,\mathrm d\theta\,f_{n-j},
\qquad n\ge s-1.
\end{aligned}
\end{equation}

\Needspace{5\baselineskip}
\noindent\textbullet\ \textbf{Implicit \(s\)-RAM-AM scheme:}
\begin{equation}
\label{eq:RAM_AM_form}
\begin{aligned}
y_{n+1}&=y_n+hf(t_n^\tau,\hat y_n^\tau)+h\sum_{j=-1}^{s-2}\bigl(c_j^{[s]}-q_j^{[s]}(\tau_{n+1})\bigr)f_{n-j},\\
\hat y_n^\tau&:=y_n+h\sum_{j=-1}^{s-2}\int_0^{\tau_{n+1}}q_j^{[s]}(\theta)\,\mathrm d\theta\,f_{n-j},
\qquad n\ge\max\{s-2,0\}.
\end{aligned}
\end{equation}
%In the implicit scheme, \(f_{n+1}=f(t_{n+1},y_{n+1})\), and the predictor and the next value are determined together. 
Unique solvability of the implicit scheme for sufficiently small \(h\) is established in Lemma~\ref{lem:well_defined}.

The implicit randomized formula \eqref{eq:RAM_AM_form} does not inherit A-stability from its deterministic counterpart, as shown in Section~\ref{subsec:mu_RAM2} for the case \(s=2\).
We therefore seek a modification to improve the stability properties without reducing the convergence rate. 
The AM residual is suitable for this purpose: when evaluated at exact grid values, it is the integral of the interpolation error. For fixed previous values, define this residual by
\begin{equation}
\label{eq:AM_step_residual}
\mathcal R_n^{\mathrm{AM},s}(y_{n+1}):=y_{n+1}-y_n-h\sum_{j=-1}^{s-2}c_j^{[s]}f_{n-j}.
\end{equation}
For a finite constant \(M_\mu>0\), we let \(\mu(\cdot):[0,1]\to[0,M_\mu]\) be a deterministic Borel measurable function. Then we introduce an extended variant of \(s\)-RAM-AM as follows.

\Needspace{5\baselineskip}
\noindent\textbullet\ \textbf{Residual-damped \(s\)-RAM-AM family:}
\begin{equation}
\label{eq:RAM_damped_form}
\begin{aligned}
\hat y_n^{\tau,\mu}&=y_n+h\sum_{j=-1}^{s-2}\int_0^{\tau_{n+1}}q_j^{[s]}(\theta)\,\mathrm d\theta\,f_{n-j}+\mu(\tau_{n+1})\mathcal R_n^{\mathrm{AM},s}(y_{n+1}),\\
y_{n+1}&=y_n+hf(t_n^\tau,\hat y_n^{\tau,\mu})+h\sum_{j=-1}^{s-2}\bigl(c_j^{[s]}-q_j^{[s]}(\tau_{n+1})\bigr)f_{n-j},
\end{aligned}
\end{equation}
where $\mathcal R_n^{\mathrm{AM},s}(y_{n+1})$ is defined by \eqref{eq:AM_step_residual}.
Here and below, \(\hat y_n^{\tau,\mu}(v)\) denotes the predictor obtained by replacing the occurrence of \(y_{n+1}\) in the first equation of \eqref{eq:RAM_damped_form} with a candidate value \(v\). The choice \(\mu=0\) recovers \eqref{eq:RAM_AM_form}, with \(\hat y_n^{\tau,0}=\hat y_n^\tau\). Owing to \eqref{eq:AM_step_residual} and the second equation of \eqref{eq:RAM_damped_form}, we have
\[
\mathcal R_n^{\mathrm{AM},s}(y_{n+1})=h\Bigl[f(t_n^\tau,\hat y_n^{\tau,\mu})-\sum_{j=-1}^{s-2}q_j^{[s]}(\tau_{n+1})f_{n-j}\Bigr].
\]
The correction is controlled by the same interpolation estimates
and leaves the centered quadrature term unchanged, allowing a common
convergence analysis for all bounded choices of \(\mu\).
Parameter choices for improved stability and efficient implementation
are examined in Section~\ref{sec:Probabilistic_stability}.
\newline

\noindent\textbf{Examples.} For \(s=2\), the two undamped schemes \eqref{eq:RAB_AB_form} and \eqref{eq:RAM_AM_form} take the following forms:
\begin{enumerate}
\item \textbf{2-RAB-AB:}
\begin{equation}
\label{eq:2-RAB-AB}
\begin{cases}
y_{n+1}=y_n+hf(t_n^\tau,\hat y_n^\tau)+h\bigl(\frac12-\tau_{n+1}\bigr)f_n+h\bigl(\tau_{n+1}-\frac12\bigr)f_{n-1},\\[2pt]
\hat y_n^\tau=y_n+h\bigl(\tau_{n+1}+\frac{\tau_{n+1}^2}{2}\bigr)f_n-\frac{\tau_{n+1}^2h}{2}f_{n-1}.
\end{cases}
\end{equation}
\item \textbf{2-RAM-AM:}
\begin{equation}
\label{eq:2-RAM-AM}
\begin{cases}
y_{n+1}=y_n+hf(t_n^\tau,\hat y_n^\tau)+h\bigl(\tau_{n+1}-\frac12\bigr)f_n+h\bigl(\frac12-\tau_{n+1}\bigr)f_{n+1},\\[2pt]
\hat y_n^\tau=y_n+h\bigl(\tau_{n+1}-\frac{\tau_{n+1}^2}{2}\bigr)f_n+\frac{\tau_{n+1}^2h}{2}f_{n+1}.
\end{cases}
\end{equation}
\end{enumerate}
Under the assumptions of Theorems~\ref{thm:conver_RAB} and \ref{thm:conver_RAM}, both schemes have global convergence order \(2.5\). Next we compare our construction with two existing methods of order \(2.5\). The randomized Taylor method of Heinrich--Milla \cite{HeinrichMilla2008} reads
\begin{equation}
\label{eq:RTaylor_2.5}
y_{n+1}=y_n+hf\bigl(t_n^\tau,y_n+\tau_{n+1}hK_n+\frac{\tau_{n+1}^2h^2}{2}G_n\bigr)+h^2\bigl(\frac12-\tau_{n+1}\bigr)G_n,
\end{equation}
\[
K_n=f(t_n,y_n),\qquad G_n=f_t(t_n,y_n)+f_y(t_n,y_n)K_n.
\]
Here \(f_y\) denotes the Jacobian matrix of \(f\) with respect to the state variable. 
This scheme requires \(f_t\) and \(f_yf\), with higher derivatives appearing at higher orders.

Daun \cite{Daun2011} later proposed derivative-free randomized methods, where the order \(2.5\) scheme is given by
\begin{equation}
\label{eq:free_Daun_2.5}
\begin{aligned}
y_{n+1}={}&y_n+\frac h2(K_0+K_2)
+hf\bigl(t_n^\tau,y_n+\tau_{n+1}hK_0+\frac{\tau_{n+1}^2h}{2}(K_2-K_0)\bigr)\\
&-h\bigl((1-\tau_{n+1})K_0+\tau_{n+1}K_2\bigr).
\end{aligned}
\end{equation}
Here
\[
\begin{aligned}
K_0&=f(t_n,y_n),\\
\widetilde y_{n+1}&=y_n+hK_0,& K_1&=f(t_{n+1},\widetilde y_{n+1}),\\
\bar y_{n+1}&=y_n+\frac h2(K_0+K_1),& K_2&=f(t_{n+1},\bar y_{n+1}).
\end{aligned}
\]
Compared with this derivative-free method, 
%it relies on additional deterministic stages. 
the randomized Adams schemes can be computationally cheaper in terms of evaluations of the vector field at every step.
%
%use the same grid-point interpolant for prediction and correction. Higher orders are obtained by incorporating additional grid-point values.

\section{Convergence analysis of the randomized Adams schemes}
\label{sec:convergence_analysis}
%The construction of Section~\ref{sec:Adams_construction} leaves the randomized quadrature error as the principal source of the global error. 
In this section we first estimate the randomized quadrature error, with the aid of which we prove convergence of the proposed explicit and implicit Adams schemes in Section~\ref{sec:Adams_construction}. 
%The H\"older case is treated in Section~\ref{subsec:Holder_convergence}.
\begin{assumption}[Local Lipschitz continuity]
\label{ass:local_Lipschitz}
Let the continuous function \(f\) be locally Lipschitz continuous in the state variable, uniformly in time. More precisely, for every \(\mathscr R>0\), there exists \(K_{\mathscr R}>0\) such that
\[
|f(t,y_1)-f(t,y_2)|\le K_{\mathscr R}|y_1-y_2|,
\quad t\in[\hat t,\hat T],\quad |y_1|,|y_2|\le\mathscr R.
\]
\end{assumption}
Under this assumption, the initial value problem \eqref{eq:IVP} has a unique local solution. Throughout the convergence analysis, we assume that \([\hat t,\hat T]\) is contained in its interval of existence. Since the solution is continuous, there exists \(\mathcal M>0\) such that
\begin{equation}
\label{eq:solution_boundedness}
|y(t)|\le\mathcal M,\qquad t\in[\hat t,\hat T].
\end{equation}
For later use, we denote
\[
F(\cdot):=f(\cdot,y(\cdot)),\qquad
\|f\|_0:=\sup_{\substack{t\in[\hat t,\hat T]\\ |y|\le\mathcal M+1}}|f(t,y)|.
\]
For the implicit schemes, the following global Lipschitz condition is imposed.
\begin{assumption}[Global Lipschitz continuity]
\label{ass:Lipschitz}
There exists a constant \(L>0\) such that, for any \(y_1,y_2\in\mathbb R^d\),
\[
|f(t,y_1)-f(t,y_2)|\le L|y_1-y_2|,\qquad t\in[\hat t,\hat T].
\]
\end{assumption}
Since \(f(\cdot,0)\) is bounded, Assumption~\ref{ass:Lipschitz} implies the linear growth in the state variable. The solution therefore exists uniquely on \([\hat t,\hat T]\) and satisfies \eqref{eq:solution_boundedness} on this interval.

We formulate the regularity conditions using the mixed derivatives \(\partial_t^aD_y^b f\), where \(a,b\in\mathbb N_0\) and \(D_y^b f\) is the \(b\)th derivative in the state variable. For these derivatives, we let \(|\cdot|\) denote the induced multilinear operator norm, with \(D_y^0f=f\).
\begin{assumption}[Weak temporal regularity]
\label{ass:Smoothness}
Given \(s\in\mathbb N\), let the mixed derivatives \(\partial_t^aD_y^b f\) with \(a+b\le s-1\) exist and be continuous. For every \(\mathscr R>0\), there are \(\mathcal L_{s,\mathscr R}>0\) and a nonnegative function \(g_{s,\mathscr R}\in L^2(\hat t,\hat T)\) such that, whenever \(a+b=s-1\),
\begin{equation}
\label{eq:f_weak_regularity}
\big|\partial_t^aD_y^b f(t,x)-\partial_t^aD_y^b f(r,z)\big|
\le\int_r^t g_{s,\mathscr R}(v)\,\mathrm dv+\mathcal L_{s,\mathscr R}|x-z|
\end{equation}
for \(\hat t\le r\le t\le\hat T\) and \(|x|,|z|\le\mathscr R\).
\end{assumption}
The integral bound in \eqref{eq:f_weak_regularity} allows the highest time derivatives to be weak derivatives controlled by an \(L^2\) function, uniformly on bounded sets of state values. We use the Sobolev space \(W^{s,2}(\hat t,\hat T;\mathbb R^d)\), endowed with the norm
\[
\|G\|_s:=\Big(\sum_{j=0}^{s}\int_{\hat t}^{\hat T}|G^{(j)}(r)|^2\,\mathrm dr\Big)^{1/2},
\quad
G \in W^{s,2}(\hat t,\hat T;\mathbb R^d),
\]
where the derivatives are understood in the weak sense.
\begin{lemma}[Sobolev regularity along the solution]
\label{lem:trajectory_regularity}
Let Assumptions~\ref{ass:local_Lipschitz} and \ref{ass:Smoothness} hold. Then \(F ( \cdot ) :=f(\cdot,y(\cdot))\) belongs to \(W^{s,2}(\hat t,\hat T;\mathbb R^d)\).
\end{lemma}
\begin{proof}
Since \(y'=F\) and \(|F(t)|\le\|f\|_0\), we have
\begin{equation}
\label{eq:solution_time_Lipschitz}
|y(t)-y(r)|\le\|f\|_0|t-r|,\qquad t,r\in[\hat t,\hat T].
\end{equation}
By Assumption~\ref{ass:Smoothness}, the mixed derivatives of \(f\) through total order \(s-1\) are continuous. The chain rule implies \(y\in C^s\) and \(F\in C^{s-1}\), with \(F^{(s-1)}\) a finite linear combination of terms
\begin{equation}
\label{eq:trajectory_chain_terms}
\partial_t^aD_y^b f(t,y(t))
\big[y^{(\nu_1)}(t),\ldots,y^{(\nu_b)}(t)\big],
\qquad a+\nu_1+\cdots+\nu_b=s-1,\quad \nu_i\ge1.
\end{equation}
For \(b=0\), the term is \(\partial_t^{s-1}f(t,y(t))\), which reduces to \(F(t)\) when \(s=1\). In each term, \(a+b\le s-1\). The factors \(y^{(\nu_i)}\) and the coefficient functions with \(a+b<s-1\) are continuously differentiable along the solution, hence bounded and Lipschitz continuous.

For \(a+b=s-1\), \eqref{eq:f_weak_regularity} and \eqref{eq:solution_time_Lipschitz} imply
\[
\big|\partial_t^aD_y^b f(t,y(t))-\partial_t^aD_y^b f(r,y(r))\big|
\le\int_r^t\big[g_{s,\mathcal M+1}(v)+\mathcal L_{s,\mathcal M+1}\|f\|_0\big]\,\mathrm dv,
\qquad r\le t.
\]
Thus each highest-order coefficient in \eqref{eq:trajectory_chain_terms} is absolutely continuous along the solution and has a weak derivative in \(L^2\). The product rule in \eqref{eq:trajectory_chain_terms} now gives \(F^{(s-1)}\in W^{1,2}\), thus \(F\in W^{s,2}\).
\end{proof}

For \(\star\in\{\mathrm{AB},\mathrm{AM}\}\), the first update advances from \(t_{n_\star}\) to \(t_{n_\star+1}\), where
\begin{equation}
\label{eq:starting_indices}
n_{\mathrm{AB}}:=s-1,\qquad n_{\mathrm{AM}}:=\max\{s-2,0\}.
\end{equation}
Throughout the analysis, we assume \(h\le\min\{1,T/s\}\), and the starting values are exact:
\[
y_j^{\star,s}=y(t_j),\qquad 0\le j\le n_\star,\quad \star\in\{\mathrm{AB},\mathrm{AM}\}.
\]
To distinguish between explicit and implicit schemes, we use \(y_n^{\mathrm{AB},s}\) for \eqref{eq:RAB_AB_form} and \(y_n^{\mathrm{AM},s}\) for \eqref{eq:RAM_damped_form}, including the particular case \(\mu\equiv0\). 
%The Sobolev error bounds below also admit deterministic starting values satisfying
%\begin{equation}
%\label{eq:starting_accuracy}
%\max_{0\le j\le n_\star}|y(t_j)-y_j^{\star,s}|\le %C_{\mathrm{st}}h^{s+\frac12},
%\end{equation}
%since the starting error enters the error recursions additively.

\subsection{Convergence analysis of randomized integral formulas}
\label{subsec:Random_int}
Randomized quadrature goes back to \cite{Haber1966,Haber1967}, whose error estimates under low temporal regularity are given in \cite{KruseWu2017,Wu2022}. For the Adams formulas, we first estimate the interpolation residual using square-integrable weak derivatives.
For \(n_{\mathrm{AB}}\le n<N_h\) in the AB formula and \(n_{\mathrm{AM}}\le n<N_h\) in the AM formula, the interpolation residuals are given by
\begin{equation}
\label{eq:interpolation_residuals}
\begin{aligned}
\rho_{t_n}^{\mathrm{AB},s}(\theta)
&:=F(t_n+\theta h)-\sum_{j=0}^{s-1}p_j^{[s]}(\theta)F(t_{n-j}),\\
\rho_{t_n}^{\mathrm{AM},s}(\theta)
&:=F(t_n+\theta h)-\sum_{j=-1}^{s-2}q_j^{[s]}(\theta)F(t_{n-j}),
\qquad 0\le\theta\le1.
\end{aligned}
\end{equation}

\begin{lemma}
\label{lem:weak_interpolation}
Let Assumptions~\ref{ass:local_Lipschitz} and \ref{ass:Smoothness} hold. For \(\star\in\{\mathrm{AB},\mathrm{AM}\}\) and \(n_\star\le n<N_h\), one has
\begin{equation}
\label{eq:weak_interpolation_bound}
\sup_{0\le\theta\le1}|\rho_{t_n}^{\star,s}(\theta)|
\le\bar C_s^\star h^{s-\frac12}
\Big(\int_{t_{n-n_\star}}^{t_{n+1}}|F^{(s)}(r)|^2\,\mathrm dr\Big)^{1/2},
\end{equation}
where \(n_\star\) is defined in \eqref{eq:starting_indices} and \(\bar C_s^\star\) depends only on \(s\).
\end{lemma}
\begin{proof}
By Lemma~\ref{lem:trajectory_regularity}, \(F\in W^{s,2}\). Denote \(I:=[a,b] := [t_{n-n_\star},t_{n+1}]\) and $|I| := b -a =  t_{n+1} - t_{n-n_\star}$. Clearly, \(|I|\le sh\). By the integral Taylor formula,
\[
F(t)=\sum_{j=0}^{s-1}\frac{F^{(j)}(a)}{j!}(t-a)^j
+\frac{1}{(s-1)!}\int_a^t(t-r)^{s-1}F^{(s)}(r)\,\mathrm dr,
\quad
t \in I,
\]
where the integral remainder can be bounded uniformly on $I$ by
\[
\frac{|I|^{s-\frac12}}{(s-1)!\sqrt{2s-1}}\|F^{(s)}\|_{L^2(I)}.
\]
Noting that polynomials of degree at most \(s-1\) cause no interpolation error and the Lagrange basis coefficients on \([0,1]\) are bounded by a constant depending only on \(s\), one can apply the interpolation operator to the Taylor remainder to show \eqref{eq:weak_interpolation_bound}.
\end{proof}

\Needspace{5\baselineskip}
To estimate the accumulated randomized quadrature error, we rely on the following discrete-time Burkholder--Davis--Gundy inequality \cite{Burkholder1972}.

\begin{lemma}[BDG inequality]
\label{lem:BDG}
Let \((\Omega,\mathcal{F},(\mathcal{F}_n^\tau)_{n\in\mathbb{N}_0},\mathbb{P})\) be a filtered probability space, and let \((X^n)_{n\in\mathbb{N}_0}\) be an \(\mathbb{R}^d\)-valued discrete-time martingale with respect to \((\mathcal{F}_n^\tau)_{n\in\mathbb{N}_0}\). Then, for each \(p\in[1,\infty)\), there exist positive constants \(c_p\) and \(C_p\), independent of \(n\), such that for every \(n\in\mathbb{N}_0\), 
	\[
	c_p \Big\| [X]_n^{\frac12} \Big\|_{L^p(\Omega)}
	\le
	\Big\| \max_{j\in[n]_0} |X^j| \Big\|_{L^p(\Omega)}
	\le
	C_p \Big\| [X]_n^{\frac12} \Big\|_{L^p(\Omega)},
	\]
where
	$
	[X]_n = |X^0|^2 + \sum_{k=1}^n|X^k - X^{k-1}|^2
	$
	is the quadratic variation of \((X^n)_{n \in \mathbb{N}_0}\).
\end{lemma}

\begin{theorem}[Randomized quadrature error]
\label{the:Random_int}
Let Assumptions~\ref{ass:local_Lipschitz} and \ref{ass:Smoothness} hold and let \(h\in(0,\min\{1,T/s\}]\). For every \(p\in[1,\infty)\), the randomized quadrature formulas \eqref{eq:RAB_Residual_func} and \eqref{eq:RAM_Residual_func} satisfy
\[
\Big\|\max_{k\in[N_h]_0}\Big|\sum_{j=n_\star}^{k-1}\tilde{\mathcal T}_j^{\star,s}\Big|\Big\|_{L^p(\Omega)}
\le\mathcal C_s^\star h^{s+\frac12},\qquad \star\in\{\mathrm{AB},\mathrm{AM}\},
\]
where \(n_\star\) is defined in \eqref{eq:starting_indices} and \(\mathcal C_s^\star\) is independent of \(h\).
\end{theorem}
\begin{proof}
Combining \eqref{eq:RAB_Residual_func} and \eqref{eq:RAM_Residual_func} with \eqref{eq:interpolation_residuals} gives
\begin{equation}
\label{eq:hT_decom}
\tilde{\mathcal T}_n^{\star,s}
=h\int_0^1\rho_{t_n}^{\star,s}(\theta)\,\mathrm d\theta
-h\rho_{t_n}^{\star,s}(\tau_{n+1})
\end{equation}
for \(\star\in\{\mathrm{AB},\mathrm{AM}\}\) and \(n_\star\le n<N_h\). We give the estimate first for AB. Since \(F(\cdot)\) is deterministic and \(\tau_{n+1}\) is independent of \(\mathcal F_n^\tau\),
\[
\mathbb E[\tilde{\mathcal T}_n^{\mathrm{AB},s}\mid\mathcal F_n^\tau]=0.
\]
Thus \(X_k^{\mathrm{AB},s}:=\sum_{j=s-1}^{k-1}\tilde{\mathcal T}_j^{\mathrm{AB},s}\), \(k\in[N_h]_0\), is an \(\mathcal F_k^\tau\)-martingale starting at zero. Thanks to Lemma~\ref{lem:BDG}, we have
\begin{equation}
\label{eq:apply_BDG}
\Big\|\max_{k\in[N_h]_0}|X_k^{\mathrm{AB},s}|\Big\|_{L^p(\Omega)}
\le C_p\Big\|\Big(\sum_{j=s-1}^{N_h-1}|\tilde{\mathcal T}_j^{\mathrm{AB},s}|^2\Big)^{1/2}\Big\|_{L^p(\Omega)}.
\end{equation}
By \eqref{eq:weak_interpolation_bound}, we further infer
\begin{equation}
\label{eq:hT_boundedness}
|\tilde{\mathcal T}_n^{\mathrm{AB},s}|
\le 2\bar C_s^{\mathrm{AB}}h^{s+\frac12}
\Big(\int_{t_{n-s+1}}^{t_{n+1}}|F^{(s)}(r)|^2\,\mathrm dr\Big)^{1/2}.
\end{equation}
%For either formula, the intervals \([t_{n-n_\star},t_{n+1}]\) overlap at most \(n_\star+1\le s\) times apart from endpoints, thus
Noting that \(n_\star+1\le s\), we deduce
\begin{equation}
\label{eq:stencil_overlap}
\sum_{n=n_\star}^{N_h-1}\int_{t_{n-n_\star}}^{t_{n+1}}|F^{(s)}(r)|^2\,\mathrm dr
\le s\int_{\hat t}^{\hat T}|F^{(s)}(r)|^2\,\mathrm dr.
\end{equation}
Plugging these estimates into \eqref{eq:apply_BDG} yields
\[
\Big\|\max_{k\in[N_h]_0}|X_k^{\mathrm{AB},s}|\Big\|_{L^p(\Omega)}
\le2C_p\bar C_s^{\mathrm{AB}}\sqrt{s}\,\|F\|_s h^{s+\frac12}.
\]
This proves the desired estimate for the AB formula.
For AM, the same argument uses the AM residual in \eqref{eq:hT_decom} and starts the sum at \(n_{\mathrm{AM}}\). In both cases we may take
\[
\mathcal C_s^\star:=2C_p\bar C_s^\star\sqrt{s}\,\|F\|_s,
\qquad \star\in\{\mathrm{AB},\mathrm{AM}\}.
\]
The proof is complete.
\end{proof}
\subsection{Convergence analysis of the \texorpdfstring{$s$}{s}-RAB-AB schemes}
The explicit scheme is well-defined and adapted to \((\mathcal F_n^\tau)_{n\ge0}\). 
We first define the increment function
\begin{equation}
\label{eq:RAB_increment_function}
\Phi_h^{\mathrm{AB},s}(Y_n,t_n;\tau):=hf(t_n+\tau h, \mathcal H_h^{\mathrm{AB},s}(Y_n,t_n;\tau))+ h\sum_{j=0}^{s-1}\big(b_j^{[s]}- p_j^{[s]}(\tau)\big)f(t_n-jh,y_{n-j}),
\end{equation}
where \(Y_n:=(y_n,\dots,y_{n-s+1})^\top\) and
\[
\mathcal H_h^{\mathrm{AB},s}(Y_n,t_n;\tau):=y_n + h\sum_{j=0}^{s-1}\int_0^{\tau} p_j^{[s]}(\theta) \,\mathrm d\theta\, f(t_n-jh, y_{n-j}).
\]
On bounded sets, the increment admits the following Lipschitz estimate.

\begin{lemma}
\label{lem:Lip}
Let Assumption~\ref{ass:local_Lipschitz} hold and fix \(h\in(0,1]\).
For \(s-1\le n<N_h\), consider the two history vectors
\(Y_n^{(i)}:=(y_n^{(i)},\ldots,y_{n-s+1}^{(i)})^\top\), \(i\in\{1,2\}\).
Suppose their entries satisfy \(|y_{n-j}^{(i)}|\le\mathcal M+1\)
for \(0\le j\le s-1\), where \(\mathcal M\) comes from
\eqref{eq:solution_boundedness}. Then for every \(\tau\in(0,1)\), the increment function \(\Phi_h^{\mathrm{AB},s}\) defined by \eqref{eq:RAB_increment_function} satisfies
\[
\big|\Phi_h^{\mathrm{AB},s}(Y_n^{(1)},t_n;\tau)
    -\Phi_h^{\mathrm{AB},s}(Y_n^{(2)},t_n;\tau)\big|
\le hL_{\mathcal M+1}^{\mathrm{AB},s}
    \sum_{j=0}^{s-1}|y_{n-j}^{(1)}-y_{n-j}^{(2)}|,
\]
where \(L_{\mathcal M+1}^{\mathrm{AB},s}\) is independent of \(h\).
\end{lemma}

\begin{proof}
We first bound the predictors to determine the ball on which we use the local Lipschitz estimate for \(f\). Set
\[
B_{s}^{\mathrm{AB}}:=\max_{0\le j\le s-1}\sup_{0\leq \theta\leq 1}\big|p_j^{[s]}(\theta)\big|,\qquad \hat{r}:=B_{s}^{\mathrm{AB}} s\|f\|_0.
\]
Since \(h\le1\) and \(0<\tau<1\), the definition of \(B_s^{\mathrm{AB}}\) gives
\begin{equation}
\label{eq:H_boundedness}
\big|\mathcal H_h^{\mathrm{AB},s}(Y_n^{(i)},t_n;\tau)\big| \le \mathcal{M}+1+\hat r, \quad i \in\{1,2\}.
\end{equation}
For simplicity, write \(\mathcal H_h^{(i)}:=\mathcal H_h^{\mathrm{AB},s}(Y_n^{(i)},t_n;\tau)\). Subtracting the increments and bounding each difference by local Lipschitz continuity, we deduce
\[
\begin{aligned}
&\big|\Phi_h^{\mathrm{AB},s}(Y_n^{(1)}, t_n;\tau)- \Phi_h^{\mathrm{AB},s}(Y_n^{(2)}, t_n;\tau)\big| \\
&\leq
hK_{\mathcal{M}+1}\sum_{j=0}^{s-1}\big|b_j^{[s]}- p_j^{[s]}(\tau)\big|\cdot|y_{n-j}^{(1)}-y_{n-j}^{(2)}|
+ hK_{\mathcal{M}+1+\hat r} \big|\mathcal H_h^{(1)}-\mathcal H_h^{(2)}\big|.
\end{aligned}
\]
As \(h \in (0,1]\) and \(\tau \in(0,1)\), it follows that
\[
\big|\mathcal H_h^{(1)}-\mathcal H_h^{(2)}\big| \leq |y_n^{(1)}-y_n^{(2)}| + B_{s}^{\mathrm{AB}} K_{\mathcal{M}+1}\sum_{j=0}^{s-1}|y_{n-j}^{(1)}-y_{n-j}^{(2)}|.
\]
Since \(b_j^{[s]}=\int_{0}^{1} p_j^{[s]}(\theta)\,\mathrm{d}\theta\), it follows that \(\big|b_j^{[s]}-p_j^{[s]}(\tau)\big|\leq 2B_s^{\mathrm{AB}}\).
Combining the above estimates, we take
\[
L_{\mathcal{M}+1}^{\mathrm{AB},s}:=K_{\mathcal{M}+1+\hat r}(1+B_{s}^{\mathrm{AB}} K_{\mathcal{M}+1})+2B_{s}^{\mathrm{AB}} K_{\mathcal{M}+1}
\]
to complete the proof.
\end{proof}
To apply Lemma~\ref{lem:Lip} at every step, we now show that the numerical solution stays in the ball of radius \(\mathcal M+1\).
\begin{lemma}
\label{lem:NUM_boundness}
Suppose Assumptions~\ref{ass:local_Lipschitz} and \ref{ass:Smoothness} hold. Then there exists \(h_s^{\mathrm{AB}}\in(0,1]\) such that, whenever \(h\in(0,h_s^{\mathrm{AB}}]\), the \(s\)-RAB-AB solution satisfies
\[
|y_n^{\mathrm{AB},s}|\le\mathcal M+1,\qquad n\in[N_h]_0.
\]
\end{lemma}
\begin{proof}
For brevity, denote
\[
Y_j^{\mathrm{AB},s}:=(y_j^{\mathrm{AB},s},\ldots,y_{j-s+1}^{\mathrm{AB},s})^\top,
\qquad Y(t_j):=(y(t_j),\ldots,y(t_{j-s+1}))^\top.
\]
We use the exact starting values specified after \eqref{eq:starting_indices}. For \(j\ge s-1\), define the local truncation error by
\[
\hat e_{j+1}^{\mathrm{AB},s}:=y(t_{j+1})-y(t_j)
-\Phi_h^{\mathrm{AB},s}(Y(t_j),t_j;\tau_{j+1}).
\]
By \eqref{eq:RAB_Residual_func},
\begin{equation}
\label{eq:RAB_trun}
\begin{aligned}
\hat e_{j+1}^{\mathrm{AB},s}
=\tilde{\mathcal T}_j^{\mathrm{AB},s}
+h\Big[f(t_j^\tau,y(t_j^\tau))
-f\big(t_j^\tau,\mathcal H_h^{\mathrm{AB},s}(Y(t_j),t_j;\tau_{j+1})\big)\Big].
\end{aligned}
\end{equation}
Integrating the AB residual in \eqref{eq:interpolation_residuals} up to the random node, we have
\begin{equation}
\label{eq:AB_stage_residual}
y(t_j^\tau)-\mathcal H_h^{\mathrm{AB},s}(Y(t_j),t_j;\tau_{j+1})
=h\int_0^{\tau_{j+1}}\rho_{t_j}^{\mathrm{AB},s}(\theta)\,\mathrm d\theta.
\end{equation}
Thanks to \eqref{eq:H_boundedness}, the local Lipschitz bound applies in \eqref{eq:RAB_trun}. Since \(h\le1\), it follows from \eqref{eq:hT_decom} and \eqref{eq:AB_stage_residual} that
\[
|\hat e_{j+1}^{\mathrm{AB},s}|
\le(2+K_{\mathcal M+1+\hat r})h\sup_{0\le\theta\le1}|\rho_{t_j}^{\mathrm{AB},s}(\theta)|.
\]
After summing \eqref{eq:weak_interpolation_bound} over \(j\), the Cauchy--Schwarz inequality yields
\begin{equation}
\label{eq:residual_budget}
\begin{aligned}
h\sum_{j=s-1}^{N_h-1}\sup_{0\le\theta\le1}|\rho_{t_j}^{\mathrm{AB},s}(\theta)|
\le\bar C_s^{\mathrm{AB}}h^{s+\frac12}\sqrt{N_h}\,
\Big(\sum_{j=s-1}^{N_h-1}\int_{t_{j-s+1}}^{t_{j+1}}|F^{(s)}(r)|^2\,\mathrm dr\Big)^{1/2}
\le\mathcal B_s^{\mathrm{AB}}h^s,
\end{aligned}
\end{equation}
where \(\mathcal B_s^{\mathrm{AB}}:=\bar C_s^{\mathrm{AB}}\sqrt{sT}\,\|F\|_s\), the last inequality follows from \eqref{eq:stencil_overlap} and \(N_hh\le T\). Hence
\[
\sum_{j=s-1}^{N_h-1}|\hat e_{j+1}^{\mathrm{AB},s}|
\le(2+K_{\mathcal M+1+\hat r})\mathcal B_s^{\mathrm{AB}}h^s.
\]
Define
\[
E_j^{\mathrm{AB},s}:=\max_{0\le i\le j}|y(t_i)-y_i^{\mathrm{AB},s}|.
\]
As long as the previous numerical values belong to the ball of radius \(\mathcal M+1\), Lemma~\ref{lem:Lip} yields
\[
E_{j+1}^{\mathrm{AB},s}
\le(1+shL_{\mathcal M+1}^{\mathrm{AB},s})E_j^{\mathrm{AB},s}
+|\hat e_{j+1}^{\mathrm{AB},s}|
\]
and thus iteration from the exact starting values gives
\[
E_{j+1}^{\mathrm{AB},s}
\le\sum_{i=s-1}^{j}(1+shL_{\mathcal M+1}^{\mathrm{AB},s})^{j-i}|\hat e_{i+1}^{\mathrm{AB},s}|
\le C_{\mathrm{loc}}h^s,
\]
where \(C_{\mathrm{loc}}:=(2+K_{\mathcal M+1+\hat r})\mathcal B_s^{\mathrm{AB}}\exp(sTL_{\mathcal M+1}^{\mathrm{AB},s})\).
Choose \(h_s^{\mathrm{AB}}:=\min\{1,T/s,(1+C_{\mathrm{loc}})^{-1/s}\}\). Then
\[
|y_{j+1}^{\mathrm{AB},s}|\le\mathcal M+E_{j+1}^{\mathrm{AB},s}\le\mathcal M+1.
\]
The desired claim now follows by induction.
\end{proof}

Now we are ready to show the convergence result for the \(s\)-RAB-AB schemes \eqref{eq:RAB_AB_form}.
\begin{theorem}[Convergence of the explicit family]
\label{thm:conver_RAB}
Let \(p\in[1,\infty)\), let Assumptions \ref{ass:local_Lipschitz} and \ref{ass:Smoothness} hold and let the step size satisfy \(h\in(0, h_s^{\mathrm{AB}}]\). With exact starting values, the numerical solution \(\big\{y_n^{\mathrm{AB},s}\big\}_{n\in[N_h]_0}\) generated by the \(s\)-RAB-AB schemes on the time grid \(\pi_h\) satisfies
\[
\Big\| \max_{n \in [N_h]_0}\big|y(t_{n})-y_{n}^{\mathrm{AB},s}\big|  \Big\|_{L^p(\Omega)} \leq \mathcal D_s^{\mathrm{AB}} h^{s+\frac{1}{2}},
\]
where \(\mathcal D_s^{\mathrm{AB}}\) is independent of the step size \(h\).
\end{theorem}
\begin{proof}
Using the notation of Lemma~\ref{lem:NUM_boundness} and the exact starting values, we decompose the global error as
\[
\begin{aligned}
y(t_{n+1})-y_{n+1}^{\mathrm{AB},s}&=\sum_{j=s-1}^{n}\Big[\int_{t_{j}}^{t_{j+1}}f(r,y(r))\,\mathrm{d}r- \Phi_h^{\mathrm{AB},s}\big(Y(t_j),t_j;\tau_{j+1}\big) \Big]\\
&\quad+\sum_{j=s-1}^{n}\Big[\Phi_h^{\mathrm{AB},s}\big(Y(t_j),t_j;\tau_{j+1}\big)-\Phi_h^{\mathrm{AB},s}\big(Y_j^{\mathrm{AB},s},t_j;\tau_{j+1}\big) \Big].
\end{aligned}
\]
We estimate the local defects in the first item by \eqref{eq:RAB_trun} and \eqref{eq:AB_stage_residual}, and the second one by Lemmas~\ref{lem:Lip} and \ref{lem:NUM_boundness}. For \(h\in(0,h_s^{\mathrm{AB}}]\), it follows that
\[
\begin{aligned}
|y(t_{n+1})-y_{n+1}^{\mathrm{AB},s}|&\le \Big|\sum_{j=s-1}^{n} \tilde{\mathcal T}_{j}^{\mathrm{AB},s} \Big| + h^2 K_{\mathcal M +1+\hat{r}}\sum_{j=s-1}^{n}\Big|\int_0^{\tau_{j+1}}\rho_{t_j}^{\mathrm{AB},s}(\theta)\,\mathrm{d} \theta \Big|\\
& \quad + h L_{\mathcal{M}+1}^{\mathrm{AB},s}\sum_{j=s-1}^{n}\sum_{i=0}^{s-1}|y(t_{j-i})-y_{j-i}^{\mathrm{AB},s}|.
\end{aligned}
\]
Taking the maximum over time levels up to \(n+1\) and applying \eqref{eq:residual_budget}, we obtain
\[
\begin{aligned}
E_{n+1}^{\mathrm{AB},s} \le \max_{k\in[N_h]_0}\Big|\sum_{j=s-1}^{k-1} \tilde{\mathcal T}_{j}^{\mathrm{AB},s}\Big|+ h^{s+1}K_{\mathcal M +1+\hat{r}}\mathcal B_s^{\mathrm{AB}}+h L_{\mathcal{M}+1}^{\mathrm{AB},s} s\sum_{j=s-1}^{n} E_{j}^{\mathrm{AB},s}.
\end{aligned}
\]
In view of Theorem~\ref{the:Random_int}, one can bound the \(L^p(\Omega)\)-norm of the first term on the right and arrive at
\[
\|E_{n+1}^{\mathrm{AB},s}\|_{L^p(\Omega)} \leq \big(\mathcal C_s^{\mathrm{AB}} +K_{\mathcal M +1+\hat{r}}\mathcal B_s^{\mathrm{AB}}\big)h^{s+\frac{1}{2}}+h L_{\mathcal{M}+1}^{\mathrm{AB},s} s\sum_{j=s-1}^{n} \|E_j^{\mathrm{AB},s}\|_{L^p(\Omega)}.
\]
Since \(E_n^{\mathrm{AB},s}=0\) for \(0\le n\le s-1\), we deduce from the discrete Gr\"onwall inequality that
\[
\|E_{N_h}^{\mathrm{AB},s}\|_{L^p(\Omega)} \leq \big(\mathcal C_s^{\mathrm{AB}} +K_{\mathcal M +1+\hat{r}}\mathcal B_s^{\mathrm{AB}}\big) \exp\big(L_{\mathcal{M}+1}^{\mathrm{AB},s} sT\big)h^{s+\frac{1}{2}},
\]
as required, by letting \(\mathcal D_s^{\mathrm{AB}} :=  \big(\mathcal C_s^{\mathrm{AB}} +K_{\mathcal M +1+\hat{r}}\mathcal B_s^{\mathrm{AB}}\big) \exp\big(L_{\mathcal{M}+1}^{\mathrm{AB},s} sT\big) \).
\end{proof}

\subsection{Convergence analysis of the \texorpdfstring{$s$}{s}-RAM-AM schemes}
Next we turn to the implicit schemes \eqref{eq:RAM_damped_form} and first show that they are well-posed.
\begin{lemma}[Well-definedness]
\label{lem:well_defined}
Suppose Assumption~\ref{ass:Lipschitz} holds. There exists \(h_s^{\mathrm{AM}}\in(0,\min\{1,T/s\}]\) such that, for \(h\in(0,h_s^{\mathrm{AM}}]\), the numerical solution generated by \eqref{eq:RAM_damped_form} exists uniquely for every \(\omega\in\Omega\), and \(y_n^{\mathrm{AM},s}\) is \(\mathcal F_n^\tau\)-measurable for each \(n\in[N_h]_0\).
\end{lemma}
\begin{proof}
Given the exact starting values \(y_j^{\mathrm{AM},s}=y(t_j)\), \(0\le j\le n_{\mathrm{AM}}\), suppose the numerical values up to step \(n\ge n_{\mathrm{AM}}\) have been constructed. To determine \(y_{n+1}^{\mathrm{AM},s}\), we write the implicit update as a fixed-point equation. For \(j=-1,0,\dots,s-2\) and \(\tau\in[0,1]\), denote
\begin{equation}
\label{eq:implicit_coefficients}
B_j(\tau):=c_j^{[s]}-q_j^{[s]}(\tau),\qquad
C_j(\tau):=\int_0^\tau q_j^{[s]}(\theta)\,\mathrm d\theta-\mu(\tau)c_j^{[s]}.
\end{equation}
With the previous grid values fixed, the predictor becomes
\begin{equation}
\label{eq:damped_predictor_affine}
\begin{aligned}
\hat y_n^{\tau,\mu}(v)
={}&\mu(\tau_{n+1})v+(1-\mu(\tau_{n+1}))y_n^{\mathrm{AM},s}
+hC_{-1}(\tau_{n+1})f(t_{n+1},v)
+h\sum_{j=0}^{s-2}C_j(\tau_{n+1})f_{n-j}.
\end{aligned}
\end{equation}
For each realization \(\omega\), we solve \(v=\varphi(\omega,v)\), where
\[
\varphi(\omega,v):=y_n^{\mathrm{AM},s}+hf(t_n^\tau,\hat y_n^{\tau,\mu}(v))
+hB_{-1}(\tau_{n+1})f(t_{n+1},v)
+h\sum_{j=0}^{s-2}B_j(\tau_{n+1})f_{n-j},
\]
where the random inputs on the right are evaluated at \(\omega\). 
To estimate the dependence on \(v\), define
\begin{equation}
\label{eq:AM_MAB}
M_C:=\max_{-1\le j\le s-2}\sup_{\tau\in[0,1]}|C_j(\tau)|,\qquad
M_B:=\max_{-1\le j\le s-2}\sup_{\tau\in[0,1]}|B_j(\tau)|.
\end{equation}
Recall \(0\le\mu(\tau)\le M_\mu\) for all \(\tau\in[0,1]\). Assumption~\ref{ass:Lipschitz} and \eqref{eq:damped_predictor_affine} imply
\[
|\hat y_n^{\tau,\mu}(v)-\hat y_n^{\tau,\mu}(w)|\le(M_\mu+hLM_C)|v-w|.
\]
Consequently, for \(h\le1\),
\[
|\varphi(\omega,v)-\varphi(\omega,w)|\le hL(M_\mu+hLM_C+M_B)|v-w|
\le hQ_s^{\mathrm{AM}}|v-w|,
\]
where
\begin{equation}
\label{eq:AM_Q}
Q_s^{\mathrm{AM}}:=L(M_\mu+LM_C+M_B).
\end{equation}
Choose
\begin{equation}
\label{eq:implicit_step_threshold}
0<h_s^{\mathrm{AM}}<\min\{1,T/s,(Q_s^{\mathrm{AM}})^{-1}\}.
\end{equation}
Then the Banach fixed-point theorem gives a unique value \(y_{n+1}^{\mathrm{AM},s}\).
The proof of the \(\mathcal F_n^\tau\)-measurability of \(y_n^{\mathrm{AM},s}\) is straightforward and thus omitted.
%
%%%%%%%%%%%%%%%%%%%%%%%%%%%%%%%%%%%%%%%%%%%%%%%%%%
\iffalse
To verify the measurability, consider the Picard iterates
\[
u_0(\omega):=y_n^{\mathrm{AM},s}(\omega),\qquad
u_{k+1}(\omega):=\varphi(\omega,u_k(\omega)),\qquad k\in\mathbb N_0.
\]
The previous numerical values are \(\mathcal F_n^\tau\)-measurable, \(\tau_{n+1}\) is \(\mathcal F_{n+1}^\tau\)-measurable, and \(\mu\) is Borel measurable. Since \(f\) is continuous, each \(u_k\) is \(\mathcal F_{n+1}^\tau\)-measurable. The pointwise limit
\[
y_{n+1}^{\mathrm{AM},s}(\omega)=\lim_{k\to\infty}u_k(\omega)
\]
has the same measurability property. Substitution into \eqref{eq:RAM_damped_form} also gives the \(\mathcal F_{n+1}^\tau\)-measurability of \(\hat y_n^{\tau,\mu}\). The exact starting values are deterministic, which completes the induction.
%%%%%%%%%%%%%%%%%%%%%%%%%%%%%%%%%%%%%%%%%%%%%%%
\fi
\end{proof}

%We now use the same coefficient bounds to control how errors propagate from one step to the next. Taking \(\mu\equiv0\) gives the result for the original \(s\)-RAM-AM scheme.
The next result shows $L^p(\Omega)$-convergence of the residual-damped \(s\)-RAM-AM schemes \eqref{eq:RAM_damped_form}.
\begin{theorem}[Convergence of the residual-damped implicit family]
\label{thm:conver_RAM}
Let \(p\in[1,\infty)\) be given, let Assumptions \ref{ass:Lipschitz} and \ref{ass:Smoothness} hold and let \(h\in(0,h_s^{\mathrm{AM}}]\), with \(h_s^{\mathrm{AM}}\) chosen as in Lemma~\ref{lem:well_defined}. With exact starting values, the numerical solution generated by \eqref{eq:RAM_damped_form} satisfies
\[
\Big\|\max_{n\in[N_h]_0}|y(t_n)-y_n^{\mathrm{AM},s}|\Big\|_{L^p(\Omega)}
\le\mathcal D_s^{\mathrm{AM}}h^{s+\frac12},
\]
where \(\mathcal D_s^{\mathrm{AM}}\) is independent of \(h\).
\end{theorem}
\begin{proof}
In the implicit update, collect the numerical and exact grid values as
\[
V_n^{\mathrm{AM},s}:=(y_{n+1}^{\mathrm{AM},s},y_n^{\mathrm{AM},s},\ldots,y_{n-n_{\mathrm{AM}}}^{\mathrm{AM},s})^\top,
\qquad V(t_n):=(y(t_{n+1}),y(t_n),\ldots,y(t_{n-n_{\mathrm{AM}}}))^\top.
\]
For \(V_j:=(y_{j+1},y_j,\dots,y_{j-n_{\mathrm{AM}}})^\top\), the increment in \eqref{eq:RAM_damped_form} takes the form
\[
\Phi_h^{\mathrm{AM},s}(V_j,t_j;\tau)
:=hf(t_j+\tau h,\hat y_j^{\tau,\mu})
+h\sum_{i=-1}^{s-2}B_i(\tau)f(t_{j-i},y_{j-i}),
\]
with \(B_i\) as in \eqref{eq:implicit_coefficients}. Thanks to the exact starting values, summing the increments gives
\begin{equation}
\label{eq:RAM_decomp}
\begin{aligned}
y(t_{n+1})-y_{n+1}^{\mathrm{AM},s}
={}&\sum_{j=n_{\mathrm{AM}}}^{n}\Big[\int_{t_j}^{t_{j+1}}F(r)\,\mathrm dr
-\Phi_h^{\mathrm{AM},s}\big(V(t_j),t_j;\tau_{j+1}\big)\Big]\\
&+\sum_{j=n_{\mathrm{AM}}}^{n}\Big[\Phi_h^{\mathrm{AM},s}\big(V(t_j),t_j;\tau_{j+1}\big)
-\Phi_h^{\mathrm{AM},s}\big(V_j^{\mathrm{AM},s},t_j;\tau_{j+1}\big)\Big].
\end{aligned}
\end{equation}
To estimate the second item, we denote
\[
e_j^{\mathrm{AM},s}:=y(t_j)-y_j^{\mathrm{AM},s}.
\]
Denote by \(\hat y_j^{\tau,\mu}\) and \(\bar y_j^{\tau,\mu}\) the predictors obtained by substituting the numerical values \(V_j^{\mathrm{AM},s}\) and the exact values \(V(t_j)\), respectively, into the first equation of \eqref{eq:RAM_damped_form}. Applying \eqref{eq:damped_predictor_affine} together with Assumption~\ref{ass:Lipschitz} and the bounds \(0\le\mu(\tau_{j+1})\le M_\mu\) and \(|C_i(\tau_{j+1})|\le M_C\) yields
\[
\begin{aligned}
|\bar y_j^{\tau,\mu}-\hat y_j^{\tau,\mu}|
\le{}&(M_\mu+hLM_C)|e_{j+1}^{\mathrm{AM},s}|+(1+M_\mu)|e_j^{\mathrm{AM},s}|+hLM_C\sum_{i=0}^{n_{\mathrm{AM}}}|e_{j-i}^{\mathrm{AM},s}|.
\end{aligned}
\]
Using Assumption~\ref{ass:Lipschitz}, \(|B_i(\tau)|\le M_B\), and \(h\le1\), we obtain
\begin{equation}
\label{RAM_Lip}
\begin{aligned}
&\Big|\Phi_h^{\mathrm{AM},s}\big(V(t_j),t_j;\tau_{j+1}\big)
-\Phi_h^{\mathrm{AM},s}\big(V_j^{\mathrm{AM},s},t_j;\tau_{j+1}\big)\Big|\\
&\quad\le hQ_s^{\mathrm{AM}}|e_{j+1}^{\mathrm{AM},s}|
+h(Q_s^{\mathrm{AM}}+L)\sum_{i=0}^{n_{\mathrm{AM}}}|e_{j-i}^{\mathrm{AM},s}|,
\end{aligned}
\end{equation}
where \(Q_s^{\mathrm{AM}}\) is defined in \eqref{eq:AM_Q}.
For the first item of \eqref{eq:RAM_decomp}, we insert the exact grid values into \eqref{eq:AM_step_residual} to obtain
\[
y(t_{j+1})-y(t_j)-h\sum_{i=-1}^{s-2}c_i^{[s]}F(t_{j-i})
=h\int_0^1\rho_{t_j}^{\mathrm{AM},s}(\theta)\,\mathrm d\theta.
\]
It follows from \eqref{eq:RAM_damped_form} that
\begin{equation}
\label{eq:damped_stage_residual}
y(t_j^\tau)-\bar y_j^{\tau,\mu}
=h\int_0^{\tau_{j+1}}\rho_{t_j}^{\mathrm{AM},s}(\theta)\,\mathrm d\theta
-\mu(\tau_{j+1})h\int_0^1\rho_{t_j}^{\mathrm{AM},s}(\theta)\,\mathrm d\theta.
\end{equation}
By \eqref{eq:RAM_Residual_func}, the local defect in the first sum of \eqref{eq:RAM_decomp} is
\[
\begin{aligned}
\int_{t_j}^{t_{j+1}}F(r)\,\mathrm dr
-\Phi_h^{\mathrm{AM},s}\big(V(t_j),t_j;\tau_{j+1}\big)
={}&\tilde{\mathcal T}_j^{\mathrm{AM},s}+h\big[f(t_j^\tau,y(t_j^\tau))-f(t_j^\tau,\bar y_j^{\tau,\mu})\big].
\end{aligned}
\]
Bounding the integrals in \eqref{eq:damped_stage_residual} and summing over \(j\), one has
\[
\begin{aligned}
hL\sum_{j=n_{\mathrm{AM}}}^{N_h-1}\big|y(t_j^\tau)-\bar y_j^{\tau,\mu}\big|
&\le h^2L(1+M_\mu)\sum_{j=n_{\mathrm{AM}}}^{N_h-1}\sup_{0\le\theta\le1}|\rho_{t_j}^{\mathrm{AM},s}(\theta)|\\
&\le L(1+M_\mu)\mathcal B_s^{\mathrm{AM}}h^{s+1},
\end{aligned}
\]
where \(\mathcal B_s^{\mathrm{AM}}:=\bar C_s^{\mathrm{AM}}\sqrt{sT}\,\|F\|_s\). The last step follows from \eqref{eq:weak_interpolation_bound} by the Cauchy--Schwarz inequality and \eqref{eq:stencil_overlap}.
To combine the two estimates, let 
\[
E_n^{\mathrm{AM},s}:=\max_{0\le i\le n}|e_i^{\mathrm{AM},s}|.
\] 
Summing \eqref{RAM_Lip}, absorbing the term containing \(e_{n+1}^{\mathrm{AM},s}\), and taking the maximum up to time \(t_{n+1}\) yield
\[
\begin{aligned}
(1-hQ_s^{\mathrm{AM}})E_{n+1}^{\mathrm{AM},s}
\le{}&\max_{k\in[N_h]_0}\Big|\sum_{j=n_{\mathrm{AM}}}^{k-1}\tilde{\mathcal T}_j^{\mathrm{AM},s}\Big|
+L(1+M_\mu)\mathcal B_s^{\mathrm{AM}}h^{s+1}\\
&+h\big[(n_{\mathrm{AM}}+2)Q_s^{\mathrm{AM}}+(n_{\mathrm{AM}}+1)L\big]
\sum_{j=n_{\mathrm{AM}}}^{n}E_j^{\mathrm{AM},s}.
\end{aligned}
\]
Denoting \(G_s^{\mathrm{AM}}:=(1-h_s^{\mathrm{AM}}Q_s^{\mathrm{AM}})^{-1}\),
taking \(L^p(\Omega)\)-norms and applying Theorem~\ref{the:Random_int}, we have
\[
\begin{aligned}
\|E_{n+1}^{\mathrm{AM},s}\|_{L^p(\Omega)}
\le{}&G_s^{\mathrm{AM}}\big[\mathcal C_s^{\mathrm{AM}}+L(1+M_\mu)\mathcal B_s^{\mathrm{AM}}\big]h^{s+\frac12}\\
&+hG_s^{\mathrm{AM}}\big[(n_{\mathrm{AM}}+2)Q_s^{\mathrm{AM}}+(n_{\mathrm{AM}}+1)L\big]
\sum_{j=n_{\mathrm{AM}}}^{n}\|E_j^{\mathrm{AM},s}\|_{L^p(\Omega)}.
\end{aligned}
\]
The exact starting values give \(E_{n_{\mathrm{AM}}}^{\mathrm{AM},s}=0\). The discrete Gr\"onwall inequality proves the assertion, with
\[
\mathcal D_s^{\mathrm{AM}}
:=G_s^{\mathrm{AM}}\big[\mathcal C_s^{\mathrm{AM}}+L(1+M_\mu)\mathcal B_s^{\mathrm{AM}}\big]
\exp\Big(TG_s^{\mathrm{AM}}\big[(n_{\mathrm{AM}}+2)Q_s^{\mathrm{AM}}+(n_{\mathrm{AM}}+1)L\big]\Big).
\]
This completes the proof.
\end{proof}
As a consequence of the \(L^p\)-error bounds in Theorems~\ref{thm:conver_RAB} and~\ref{thm:conver_RAM}, we obtain the following almost sure convergence result.
\begin{corollary}[Almost sure convergence]
\label{col:almost_convergence}
For \(\star\in\{\mathrm{AB},\mathrm{AM}\}\), suppose all conditions of Theorem~\ref{thm:conver_RAB} (for \(\star=\mathrm{AB}\)) or Theorem~\ref{thm:conver_RAM} (for \(\star=\mathrm{AM}\)) hold. For some \(p\in[1,\infty)\) and any \(\varepsilon \in \bigl(0,\tfrac{1}{2}\bigr)\), if the step size sequence \(\{h_i\}_{i \in \mathbb{N}} \subset (0, h_s^\star]\) satisfies \(\sum_{i=1}^{\infty} h_i^{p\varepsilon} < \infty\), then for \(\mathbb P\)-almost every \(\omega\) and all sufficiently large \(i\), one has
\begin{equation}
\label{eq:Almost_sure_inequality}
\max_{n \in [N_{h_i}]_0} \big|y(t_n^{(i)})-y_n^{\star,s}(\omega)\big|
\leq h_i^{s+\frac{1}{2}-\varepsilon},
\end{equation}
where \(t_n^{(i)}:=\hat t+nh_i\), and \(y_n^{\star,s}\) is computed with step size \(h_i\).
\end{corollary}
\begin{proof}
Markov's inequality together with Theorems~\ref{thm:conver_RAB} and~\ref{thm:conver_RAM} gives
\[
\sum_{i=1}^{\infty}\mathbb P\Big(\max_{n\in[N_{h_i}]_0}\big|y(t_n^{(i)})-y_n^{\star,s}\big|>h_i^{s+\frac12-\varepsilon}\Big)
\le(\mathcal D_s^\star)^p\sum_{i=1}^{\infty}h_i^{p\varepsilon}<\infty.
\]
The Borel--Cantelli lemma proves the assertion. For fixed \(\varepsilon\), larger \(p\) relaxes the summability condition, since \(h_i\le1\).
\end{proof}
%The same argument applies to the randomized quadrature formulas via Theorem~\ref{the:Random_int}.

\subsection{Convergence under H\"older regularity}
\label{subsec:Holder_convergence}
In this subsection we examine the convergence rate  under H\"older regularity in time, by replacing Assumption~\ref{ass:Smoothness} by the following assumption on \(f\).
\begin{assumption}[H\"older regularity]
\label{ass:Holder_data}
Let \(m\in\mathbb N_0\) and \(\gamma\in(0,1]\). Assume the mixed derivatives \(\partial_t^aD_y^b f\) with \(a+b\le m\) exist and are continuous. For every \(\mathscr R>0\), there is \(\mathcal K_{m,\mathscr R}>0\) such that, whenever \(a+b=m\),
\begin{equation}
\label{eq:f_Holder_data}
\big|\partial_t^aD_y^b f(t,x)-\partial_t^aD_y^b f(r,z)\big|
\le\mathcal K_{m,\mathscr R}\big(|t-r|^\gamma+|x-z|^\gamma\big)
\end{equation}
for \(t,r\in[\hat t,\hat T]\) and \(|x|,|z|\le\mathscr R\).
\end{assumption}
%When \(m=0\), Assumption~\ref{ass:local_Lipschitz} already supplies the spatial part of \eqref{eq:f_Holder_data} on each bounded set. Thus the additional requirement is H\"older continuity in time, locally uniformly in the state variable. In particular, the usual condition\begin{equation}\label{eq:f_weighted_Holder}|f(t_1,y)-f(t_2,y)|\le\mathcal K(1+|y|)|t_1-t_2|^\gamma,\qquad t_1,t_2\in[\hat t,\hat T],\quad y\in\mathbb R^d,\end{equation}implies Assumption~\ref{ass:Holder_data} with \(m=0\); see also \cite{KruseWu2017}.
For \(m=0\), Assumption~\ref{ass:local_Lipschitz} already gives the spatial bound in \eqref{eq:f_Holder_data}, so it suffices to check \(\gamma\)-H\"older continuity in time, uniformly for \(y\) in bounded sets.
For \(m\in\mathbb N_0\) and \(\gamma\in(0,1]\), the space \(C^{m,\gamma}([\hat t,\hat T];\mathbb R^d)\) consists of the \(m\) times continuously differentiable functions with finite norm
\[
\|G\|_{C^{m,\gamma}}:=\sum_{j=0}^{m}\|G^{(j)}\|_{L^\infty(\hat t,\hat T)}+[G^{(m)}]_\gamma,
\qquad [G]_\gamma:=\sup_{\substack{r,t\in[\hat t,\hat T]\\r\ne t}}\frac{|G(r)-G(t)|}{|r-t|^\gamma}.
\]
\begin{lemma}[H\"older regularity along the solution]
\label{lem:trajectory_Holder}
Let Assumptions~\ref{ass:local_Lipschitz} and \ref{ass:Holder_data} hold. Then \(F (\cdot) :=f(\cdot,y(\cdot))\) belongs to \(C^{m,\gamma}([\hat t,\hat T];\mathbb R^d)\).
\end{lemma}
\begin{proof}
The assumed continuity of the mixed derivatives implies \(y\in C^{m+1}\). Again, differentiating \(F\) along the solution gives terms of the form \eqref{eq:trajectory_chain_terms}, with \(m\) in place of \(s-1\). For the terms with \(a+b=m\), Assumption~\ref{ass:Holder_data} and \eqref{eq:solution_time_Lipschitz} yield
\[
\big|\partial_t^aD_y^b f(t,y(t))-\partial_t^aD_y^b f(r,y(r))\big|
\le\mathcal K_{m,\mathcal M+1}\big(1+\|f\|_0^\gamma\big)|t-r|^\gamma.
\]
The remaining coefficients and factors in \eqref{eq:trajectory_chain_terms} are bounded and Lipschitz continuous. Their products are therefore \(\gamma\)-H\"older continuous, which proves the assertion, including \(m=0\).
\end{proof}
We now rely on the H\"older regularity of \(F\) to carry out the error analysis of both schemes.
\begin{theorem}[Convergence under H\"older regularity]
\label{thm:Holder_multistep}
Let \(s\in\mathbb N\), \(m\in\{0,\ldots,s-1\}\), and \(\gamma\in(0,1]\) be fixed. Let Assumptions~\ref{ass:local_Lipschitz} and \ref{ass:Holder_data} hold. For the implicit schemes, we additionally impose Assumption~\ref{ass:Lipschitz}. With exact starting values and sufficiently small \(h\), the numerical approximations produced by explicit schemes \eqref{eq:RAB_AB_form} and the implicit ones \eqref{eq:RAM_damped_form} satisfy, for every \(p\in[1,\infty)\),
\begin{equation}
\label{eq:Holder_multistep_order}
\Big\|\max_{n\in[N_h]_0}|y(t_n)-y_n^{\star,s}|\Big\|_{L^p(\Omega)}
\le C h^{m+\gamma+\frac12},\qquad \star\in\{\mathrm{AB},\mathrm{AM}\},
\end{equation}
where \(C\) is independent of \(h\).
\end{theorem}
\begin{proof}
Owing to Lemma~\ref{lem:trajectory_Holder}, we have \(F\in C^{m,\gamma}\). On the interval \(I=[a,b]\) as defined in the proof of Lemma \ref{lem:weak_interpolation}, we denote
\[
P_m(t):=\sum_{j=0}^{m}\frac{F^{(j)}(a)}{j!}(t-a)^j,
\quad
t \in I.
\]
For \(m\ge1\), the integral Taylor formula yields
\[
F(t)-P_m(t)=\frac{1}{(m-1)!}\int_a^t(t-r)^{m-1}\big(F^{(m)}(r)-F^{(m)}(a)\big)\,\mathrm dr.
\]
Consequently,
\[
\sup_{t\in I}|F(t)-P_m(t)|\le C\|F\|_{C^{m,\gamma}}|I|^{m+\gamma}.
\]
For \(m=0\), the same bound follows from \(P_0(t)=F(a)\) and the definition of \([F]_\gamma\). Since \(m\le s-1\), both interpolation operators reproduce \(P_m\). Their bounded coefficients and \(|I|\le sh\) therefore yield
\begin{equation}
\label{eq:Holder_residual}
\sup_{0\le\theta\le1}|\rho_{t_n}^{\star,s}(\theta)|\le C_{s,m,\gamma}\|F\|_{C^{m,\gamma}}h^{m+\gamma}.
\end{equation}
For either the explicit or implicit schemes, the decomposition \eqref{eq:hT_decom} implies
\[
\mathbb E[\tilde{\mathcal T}_n^{\star,s}\mid\mathcal F_n^\tau]=0,
\qquad |\tilde{\mathcal T}_n^{\star,s}|\le2C_{s,m,\gamma}\|F\|_{C^{m,\gamma}}h^{m+\gamma+1}, \quad
\star\in\{\mathrm{AB},\mathrm{AM}\}
.
\]
Thus \(X_k^\star:=\sum_{j=n_\star}^{k-1}\tilde{\mathcal T}_j^{\star,s}\) is a martingale and using Lemma~\ref{lem:BDG} and \(N_hh\le T\) implies
\begin{equation}
\label{eq:Holder_martingale}
\Big\|\max_{k\in[N_h]_0}|X_k^\star|\Big\|_{L^p(\Omega)}
\le C_p\Big\|\Big(\sum_{j=n_\star}^{N_h-1}|\tilde{\mathcal T}_j^{\star,s}|^2\Big)^{1/2}\Big\|_{L^p(\Omega)}
\le2C_pC_{s,m,\gamma}\|F\|_{C^{m,\gamma}}\sqrt T\,h^{m+\gamma+\frac12}.
\end{equation}
Bounding the integrals in \eqref{eq:AB_stage_residual} and \eqref{eq:damped_stage_residual} by \eqref{eq:Holder_residual} and summing over \(j\), we obtain
\begin{equation}
\label{eq:Holder_predictor}
\begin{aligned}
h\sum_{j=s-1}^{N_h-1}\big|y(t_j^\tau)-\mathcal H_h^{\mathrm{AB},s}(Y(t_j),t_j;\tau_{j+1})\big|
&\le TC_{s,m,\gamma}\|F\|_{C^{m,\gamma}}h^{m+\gamma+1},\\
h\sum_{j=n_{\mathrm{AM}}}^{N_h-1}\big|y(t_j^\tau)-\bar y_j^{\tau,\mu}\big|
&\le T(1+M_\mu)C_{s,m,\gamma}\|F\|_{C^{m,\gamma}}h^{m+\gamma+1}.
\end{aligned}
\end{equation}

For the explicit scheme, \eqref{eq:RAB_trun} and \eqref{eq:Holder_residual} bound the sum of the absolute local defects by \(Ch^{m+\gamma}\) along each path. As in the proof of Lemma~\ref{lem:NUM_boundness}, this gives \(|y_j^{\mathrm{AB},s}|\le\mathcal M+1\) for sufficiently small \(h\). For the implicit scheme, \eqref{eq:implicit_step_threshold} gives \(hQ_s^{\mathrm{AM}}\le h_s^{\mathrm{AM}}Q_s^{\mathrm{AM}}<1\), so the term at the new time level can be absorbed.

We now insert the quadrature estimate \eqref{eq:Holder_martingale} and the bounds in \eqref{eq:Holder_predictor} into the error recursions of Theorems~\ref{thm:conver_RAB} and~\ref{thm:conver_RAM}. With exact starting values, the discrete Gr\"onwall inequality gives
\[
\Big\|\max_{n\in[N_h]_0}|y(t_n)-y_n^{\star,s}|\Big\|_{L^p(\Omega)}
\le C\big(h^{m+\gamma+\frac12}+h^{m+\gamma+1}\big)
\le 2C h^{m+\gamma+\frac12},
\qquad \star\in\{\mathrm{AB},\mathrm{AM}\},
\]
where the last inequality follows from \(h\le1\).
\end{proof}
%The preceding error decompositions also permit other predictors to be combined with the same Adams correction, leading to \(s\)-RAB-* and \(s\)-RAM-* schemes. For globally Lipschitz \(f\), the same argument applies to measurable predictors depending only on the supplied grid values and the current random node, provided they are uniformly Lipschitz in those grid values. The target convergence order is retained if the predictor supplied with exact grid values has an \(L^p(\Omega)\)-error of at least that order, uniformly over the time steps. Indeed, this error is multiplied by \(h\) in each update, and summation over the steps preserves its order.

\section{Probabilistic stability}
\label{sec:Probabilistic_stability}
In Section~\ref{sec:convergence_analysis} we show that one can choose any bounded damping function in \eqref{eq:RAM_damped_form} and retain the same convergence order. In this section we shall carefully choose the damping functions to improve the stability of the implicit schemes \eqref{eq:RAM_damped_form}. 
%We consider first the case \(s=2\) and then \(s=1\).
%
Our starting point is the scalar Dahlquist test equation \cite{dahlquist1963special,HairerWanner1996},
\[
    y'(t)=\lambda y(t),\qquad y(0)=1,\qquad \lambda\in\mathbb C.
\]
Let \(z:=\lambda h\) and \(\mathbb C_-:=\{z\in\mathbb C:\operatorname{Re}z<0\}\). A deterministic scheme with amplification factor \(R(z)\) is A-stable if \(|R(z)|<1\) for all \(z\in\mathbb C_-\). For a randomized recurrence \(y_{n+1}=R(z,\tau_{n+1})y_n\), we recall the following stability regions \cite{Bochacik2023,BochacikPrzybylowiczStepien2025,EisenmannJansKrusePodhaisky2026}:
\[
\begin{aligned}
    \mathcal R_{MS}&:=\big\{z\in\mathbb C:y_n\to0\text{ in }L^2(\Omega)\big\},\\
    \mathcal R_{AS}&:=\big\{z\in\mathbb C:y_n\to0\text{ almost surely}\big\},\\
    \mathcal R_{SP}&:=\big\{z\in\mathbb C:y_n\to0\text{ in probability}\big\},
\end{aligned}
\]
where the limits are taken as \(n\to\infty\). The scheme is A-stable in the corresponding sense whenever the region contains \(\mathbb C_-\).
By independence, \(\mathbb E|y_n|^2=\big(\mathbb E|R(z,\tau_1)|^2\big)^n\), and consequently
\[
    \mathcal R_{MS}=\big\{z\in\mathbb C:\mathbb E|R(z,\tau_1)|^2<1\big\}.
\]
For fixed \(z\) with \(\log|R(z,\tau_1)|\in L^2(\Omega)\), the random-product criterion \cite{BochacikPrzybylowiczStepien2025} establishes that
\begin{equation}
\label{eq:AS_SP_form}
    z\in\mathcal R_{AS}\quad\Longleftrightarrow\quad z\in\mathcal R_{SP}
    \quad\Longleftrightarrow\quad\mathbb E\log|R(z,\tau_1)|<0.
\end{equation}
Moreover, the geometric decay of \(\mathbb E|y_n|^2\) and the Borel--Cantelli lemma imply the inclusions \(\mathcal R_{MS}\subseteq\mathcal R_{AS}\subseteq\mathcal R_{SP}\).

\begin{definition}[Uniform pathwise A-stability]
\label{def:uniform_pathwise_A}
A randomized scheme with amplification factor \(R(z,\tau)\) is said to be \textit{uniformly pathwise A-stable} if, for every \(z\in\mathbb C_-\),
\begin{equation}
\label{eq:pathwise_A}
    \sup_{\tau\in[0,1]}|R(z,\tau)|<1.
\end{equation}
\end{definition}
Consequently, \(|y_n|\) decays geometrically along every sample path for each \(z\in\mathbb C_-\), which entails all three probabilistic A-stability properties. An A-stable amplification factor is L-stable if it tends to zero as \(|z|\to\infty\) in the closed left half-plane. The corresponding mean-square notion is defined as follows.
\begin{definition}[Mean-square L-stability]
\label{def:mean_square_L}
A mean-square A-stable scheme with amplification factor \(R(z,\tau)\) is said to be \textit{mean-square L-stable} if
\[
    \lim_{\substack{|z|\to\infty\\\operatorname{Re}z\le0}}\mathbb E|R(z,\tau_1)|^2=0.
\]
\end{definition}

\subsection{Stable extensions of RAM2: $s=2$}
\label{subsec:RAM2_family}
In this subsection we identify a class of uniformly pathwise A-stable RAM2 schemes with $s=2$. 
%in which one choice of the damping function simplifies the linear solves and another yields mean-square L-stability.
\subsubsection{Improving stability via residual damping}
\label{subsec:mu_RAM2}
We first show that the implicit \(2\)-RAM-AM scheme \eqref{eq:2-RAM-AM} fails to own any of the preceding A-stability properties.
\begin{lemma}
\label{lem:direct_RAM_AM_not_Astable}
The 2-RAM-AM scheme \eqref{eq:2-RAM-AM} is A-stable neither in the mean-square sense, nor in the almost sure sense, nor in probability.
\end{lemma}
\begin{proof}
Applying the scheme to \(y'=\lambda y\) yields
\[
    \hat y_0^\tau
    =
    \Big[1+z\big(\tau_1-\frac{\tau_1^2}{2}\big)\Big]y_0
    +\frac{\tau_1^2}{2}zy_{1}.
\]
Substituting this into the update formula, we obtain
\[
y_{1}=y_0+z\hat y_0^\tau+z\big(\tau_1-\frac12\big)y_0+z\big(\frac12-\tau_1\big)y_1.
\]
Rearranging it gives
\[
    y_{1}=R_2(z,\tau_1)y_0, \quad R_2(z, \tau_1)=\frac{1+\big(\tau_1+\frac{1}{2}\big) z+\big(\tau_1-\frac{\tau_1^2}{2}\big) z^2}{1+\big(\tau_1-\frac{1}{2}\big) z-\frac{\tau_1^2}{2} z^2}.
\]
It suffices to show failure of A-stability in the almost sure sense and in probability. First, for fixed \(z\), the function \(R_2(z,\tau)\) is rational in \(\tau\). Its numerator and denominator are nonzero polynomials of degree \(\le 2\); each therefore possesses finitely many zeros on \([0,1]\).

In a neighborhood of any zero, \(\log|R_2(z,\tau)|\) exhibits at most a logarithmic singularity, of the form \(C+m\log|\tau-\tau_0|\). Since
\[
\int_0^\varepsilon|\log r|^2\,\mathrm dr<\infty,
\]
it follows that \(\log|R_2(z,\tau)|\in L^2(0,1)\). This establishes that \(\mathcal R_{AS}=\mathcal R_{SP}\) is characterized by \eqref{eq:AS_SP_form}.

On the other hand, for any fixed \(\tau\in(0,1)\),
\[
R_2(-a,\tau)\longrightarrow-\big(\frac{2}{\tau}-1\big),\qquad a\to\infty.
\]
Factoring the numerator and denominator into linear factors reduces the logarithmic integral to sums of \(\int_0^1\log|\tau-c|\,\mathrm d\tau\), which is continuous in \(c\in\mathbb C\). This justifies the passage to the limit even when roots approach \([0,1]\). Consequently,
\[
    \lim_{a\to\infty}
    \int_0^1 \log |R_2(-a,\tau)|\,\mathrm d\tau
    =
    \int_0^1 \log\big(\frac{2}{\tau}-1\big)\,\mathrm d\tau
    =
    2\log 2>0.
\]
Thus \(-a\notin\mathcal R_{AS}=\mathcal R_{SP}\) for all sufficiently large \(a\). Since \(\mathcal R_{MS}\subseteq\mathcal R_{AS}\), the assertion follows.
\end{proof}
%Next we take \(s=2\) in \eqref{eq:RAM_damped_form} and seek a condition on \(\mu\) that ensures uniform pathwise A-stability.
Next we seek a condition on \(\mu\) to ensure uniform pathwise A-stability.
Taking \(s=2\) in \eqref{eq:RAM_damped_form} and collecting like terms, we obtain the following scheme.

\vspace{0.2cm}
\Needspace{5\baselineskip}
\noindent\textbullet\ \textbf{\(\mu\)-RAM2 scheme:}
\begin{equation}
\label{eq:mu-RAM2}
\begin{aligned}
    \hat y_n^{\tau,\mu}
    &=y_n+\mu(\tau_{n+1})\big(y_{n+1}-y_n\big)
    +h\tau_{n+1}(1-\tau_{n+1})f_n
    -\frac{\mu(\tau_{n+1})-\tau_{n+1}^2}{2}h\big(f_n+f_{n+1}\big),\\
    y_{n+1}
    &=y_n+hf(t_n^\tau,\hat y_n^{\tau,\mu})
    +h\Big(\tau_{n+1}-\frac12\Big)\big(f_n-f_{n+1}\big).
\end{aligned}
\end{equation}
Here 
%the added term is \(\mu(\tau_{n+1})\) times the trapezoidal residual, and 
\(\mu=0\) recovers \(2\)-RAM-AM \eqref{eq:2-RAM-AM}. For bounded damping functions, Theorems~\ref{thm:conver_RAM} and \ref{thm:Holder_multistep} give orders \(2.5\) and \(m+\gamma+\frac12\), respectively, under their stated assumptions with \(s=2\). The following stability condition covers both constant and node-dependent damping.
\begin{proposition}[Uniform pathwise A-stability of \(\mu\)-RAM2]
\label{pro:3A-RAM2}
Let \(\mu:[0,1]\to[0,M_\mu]\) be a bounded Borel measurable function satisfying
\[
    \mu(\tau)\ge\tau\qquad\text{for all }\tau\in[0,1].
\]
Then the \(\mu\)-RAM2 scheme \eqref{eq:mu-RAM2} is uniformly pathwise A-stable. 
\end{proposition}
\begin{proof}
Given a damping function \(\mu\), applying \eqref{eq:mu-RAM2} to the scalar test equation gives the amplification factor
\begin{equation}
\label{eq:R_mu_form}
    R_2(z,\tau)=\frac{1+\big(\tau+\frac12-\mu(\tau)\big)z+\big(\tau-\frac{\tau^2+\mu(\tau)}2\big)z^2}
    {1+\big(\tau-\frac12-\mu(\tau)\big)z+\frac{\mu(\tau)-\tau^2}{2}z^2}
    =:\frac{N_2(z,\tau)}{D_2(z,\tau)}.
\end{equation}
For a real-coefficient polynomial \(P(z)=1+pz+qz^2\), with \(z=a+bi\), one has
\[
    |P(z)|^2=1+2pa+p^2|z|^2+2q(a^2-b^2)+2pqa|z|^2+q^2|z|^4.
\]
A direct calculation shows
\begin{equation}
\label{eq:mu_modulus_difference}
\begin{aligned}
    |D_2(z,\tau)|^2-|N_2(z,\tau)|^2
    ={}&4\big(\mu(\tau)-\tau\big)a^2
    -a\Big[2+|z|^2\big(\tau(1-\tau)+2(\mu(\tau)-\tau)^2\big)\Big]\\
    &+|z|^4\tau(1-\tau)\big(\mu(\tau)-\tau\big).
\end{aligned}
\end{equation}
Fix \(z\in\mathbb C_-\) such that \(a=\operatorname{Re}z<0\). Since \(\mu(\tau)\ge\tau\), the right-hand side of \eqref{eq:mu_modulus_difference} is at least \(-2a>0\) for every \(\tau\in[0,1]\). In particular, \(D_2(z,\tau)\ne0\). Since \(\mu\) is bounded, \eqref{eq:R_mu_form} also bounds \(|D_2(z,\tau)|\) uniformly in \(\tau\). Hence
\[
    \sup_{\tau\in[0,1]}|R_2(z,\tau)|^2
    \le 1+\frac{2a}{\sup_{\tau\in[0,1]}|D_2(z,\tau)|^2}<1,
\]
which proves \eqref{eq:pathwise_A}.
\end{proof}

\subsubsection{A low-cost repeated-factor RAM2 method}
\label{subsec:RF_RAM2}
We next choose proper \(\mu\) to reduce the cost of solving \eqref{eq:mu-RAM2}, while retaining uniform pathwise A-stability. To this end, let us consider the linear system
\[
    y'(t)=By(t)+g(t),\qquad B\in\mathbb R^{d\times d},
\]
where \(B\) is constant. Let \(\tau=\tau_{n+1}\) and denote by \(I\) the \(d\times d\) identity matrix. Eliminating \(\hat y_n^{\tau,\mu}\) from \eqref{eq:mu-RAM2}, we find that the coefficient matrix for \(y_{n+1}\) is
\begin{equation}
\label{eq:RAM2_matrix}
        I-\Big(\mu(\tau)+\frac12-\tau\Big)hB
    +\frac{\mu(\tau)-\tau^2}{2}h^2B^2.
\end{equation}
To avoid forming \(B^2\) and reuse a single factorization, we seek \(\mu\) and a scalar function \(\alpha(\cdot)\) such that \eqref{eq:RAM2_matrix} takes the form \(\big(I-\alpha(\tau)hB\big)^2\), where comparing coefficients gives
\[
    2\alpha(\tau)=\mu(\tau)+\frac12-\tau,\qquad
    \alpha^2(\tau)=\frac{\mu(\tau)-\tau^2}{2}.
\]
We take the larger root for \(\alpha(\tau)\) to ensure \(\mu(\tau)\ge\tau\) for all \(\tau\in[0,1]\). This gives
\begin{equation}
\label{eq:RF_RAM2_parameter}
    \mu_2^{\mathrm{RF}}(\tau):=\tau+\frac12+\sqrt{2\tau(1-\tau)},
    \qquad
    \alpha_2(\tau):=\frac12+\sqrt{\frac{\tau(1-\tau)}2}.
\end{equation}
Using the notations \(M_n:=I-\alpha_2(\tau)hB\) and \(g_j:=g(t_j)\), the linear system for \(y_{n+1}\) now takes the form
\begin{equation}
\label{eq:RF_RAM2_linear_rhs}
\begin{aligned}
    M_n^2y_{n+1}
    ={}&N_2(hB,\tau)y_n
    +h\Big[g(t_n^\tau)+\Big(\tau-\frac12\Big)(g_n-g_{n+1})\Big]\\
    &+h^2B\Big[\big(\tau(1-\tau)-\alpha_2^2(\tau)\big)g_n
    -\alpha_2^2(\tau)g_{n+1}\Big]
    =:\mathfrak b_n,
\end{aligned}
\end{equation}
where \(N_2\) is the numerator in \eqref{eq:R_mu_form} with \(\mu=\mu_2^{\mathrm{RF}}\). The matrix \(M_n\) is nonsingular for every \(h>0\) whenever the spectrum of \(B\) lies in the closed left half-plane.

For general nonlinear problems, we adopt the same choice of \(\mu\) in \eqref{eq:mu-RAM2}. Using the identity \(\mu_2^{\mathrm{RF}}(\tau)-\tau^2=2\alpha_2^2(\tau)\) from \eqref{eq:RF_RAM2_parameter}, we arrive at the following scheme.
\vspace{0.2cm}
\Needspace{7\baselineskip}
\noindent\textbullet\ \textbf{RF-RAM2 scheme:}
\begin{equation}
\label{eq:RF_RAM2_scheme}
\begin{aligned}
    \hat y_n^{\tau,\mu}
    &=y_n+\mu_2^{\mathrm{RF}}(\tau_{n+1})\big(y_{n+1}-y_n\big)
    +h\tau_{n+1}(1-\tau_{n+1})f_n
    -\alpha_2^2(\tau_{n+1})h\big(f_n+f_{n+1}\big),\\
    y_{n+1}
    &=y_n+hf(t_n^\tau,\hat y_n^{\tau,\mu})
    +h\Big(\tau_{n+1}-\frac12\Big)\big(f_n-f_{n+1}\big).
\end{aligned}
\end{equation}
Here RF stands for repeated factor. Since \(\mu_2^{\mathrm{RF}}\) is bounded, the convergence orders of \eqref{eq:mu-RAM2} are preserved. Uniform pathwise A-stability follows from Proposition~\ref{pro:3A-RAM2}.

It is worthwhile to mention that the repeated factor strategy also reduces the cost of simplified Newton iteration. Suppose \(f\) is differentiable in its state variable. By \eqref{eq:RF_RAM2_scheme}, the nonlinear residual is
\[
    \mathcal F_2(v):=v-y_n-hf(t_n^\tau,\hat y_n^{\tau,\mu}(v))-h\Big(\tau-\frac12\Big)\big[f_n-f(t_{n+1},v)\big].
\]
With
\[
    J_\tau:=f_y(t_n^\tau,\hat y_n^{\tau,\mu}(v)),\qquad
    J_+:=f_y(t_{n+1},v),
\]
the chain rule yields
\begin{equation}
\label{eq:RF_RAM2_Jacobian}
    \mathcal F_2'(v)
    =I-\mu_2^{\mathrm{RF}}(\tau)hJ_\tau
    +h\Big(\tau-\frac12\Big)J_+
    +\alpha_2^2(\tau)h^2J_\tau J_+.
\end{equation}
For the simplified Newton iteration, we replace both \(J_\tau\) and \(J_+\) in \eqref{eq:RF_RAM2_Jacobian} by \(J_n:=f_y(t_n,y_n)\).
Thanks to \eqref{eq:RF_RAM2_parameter}, the coefficient matrix again factors as
\[
    I-\big(\mu_2^{\mathrm{RF}}(\tau)+\frac12-\tau\big)hJ_n
    +\alpha_2^2(\tau)h^2J_n^2
    =\big(I-\alpha_2(\tau)hJ_n\big)^2.
\]
Each correction requires two solves with \(I-\alpha_2(\tau)hJ_n\), which we factor only once per step.

\subsubsection{A mean-square L-stable RAM2 method}
\label{subsec:L_RAM2}
Uniform pathwise A-stability alone does not guarantee strong damping of stiff components. To obtain a mean-square L-stable RAM2 scheme, we eliminate the quadratic term in the numerator of \eqref{eq:R_mu_form} by taking
\begin{equation}
\label{eq:L_RAM2_parameter}
    \mu (\tau) = \mu_L(\tau):=2\tau-\tau^2.
\end{equation}
Substituting \eqref{eq:L_RAM2_parameter} into \eqref{eq:mu-RAM2} yields the following scheme.

\Needspace{5\baselineskip}
\noindent\textbullet\ \textbf{L-RAM2 scheme:}
\begin{equation}
\label{eq:L_RAM2_scheme}
\begin{aligned}
    \hat y_n^{\tau,\mu}
    &=(2\tau_{n+1}-\tau_{n+1}^2)y_{n+1}
    +(1-\tau_{n+1})^2y_n
    -h\tau_{n+1}(1-\tau_{n+1})f_{n+1},\\
    y_{n+1}
    &=y_n+hf(t_n^\tau,\hat y_n^{\tau,\mu})
    +h\Big(\tau_{n+1}-\frac12\Big)f_n
    +h\Big(\frac12-\tau_{n+1}\Big)f_{n+1}.
\end{aligned}
\end{equation}
Since \(0\le\mu_L\le1\), the convergence results of Theorems~\ref{thm:conver_RAM} and~\ref{thm:Holder_multistep} still hold.
\begin{proposition}[Mean-square L-stability of L-RAM2]
\label{pro:L_RAM2}
The L-RAM2 scheme \eqref{eq:L_RAM2_scheme} is uniformly pathwise A-stable and mean-square L-stable.
\end{proposition}
\begin{proof}
Let \(r_\tau:=\tau(1-\tau)\). Substituting \(\mu=\mu_L\) from \eqref{eq:L_RAM2_parameter} into \eqref{eq:R_mu_form} gives
\begin{equation}
\label{eq:L_RAM2_R}
    R_2^{\mathrm L}(z,\tau)=\frac{1+\big(\frac12-r_\tau\big)z}{1-\big(\frac12+r_\tau\big)z+r_\tau z^2}.
\end{equation}
Since \(\mu_L(\tau)-\tau=r_\tau\ge0\), Proposition~\ref{pro:3A-RAM2} yields uniform pathwise A-stability. The denominator has all its zeros in the open right half-plane, and from \eqref{eq:mu_modulus_difference} we obtain
\[
    |R_2^{\mathrm L}(z,\tau)|\le1,\qquad \operatorname{Re}z\le0,\quad \tau\in[0,1].
\]
For every fixed \(\tau\in(0,1)\), the coefficient \(r_\tau\) is positive. The numerator is then linear in \(z\) and the denominator is quadratic, whence
\[
    \lim_{\substack{|z|\to\infty\\\operatorname{Re}z\le0}}R_2^{\mathrm L}(z,\tau)=0.
\]
Since \(|R_2^{\mathrm L}(z,\tau)|\le1\) for every node, dominated convergence gives
\[
    \lim_{\substack{|z|\to\infty\\\operatorname{Re}z\le0}}\mathbb E|R_2^{\mathrm L}(z,\tau_1)|^2=0.
\]
Together with the A-stability established above, this proves mean-square L-stability.
\end{proof}

\begin{figure}[htbp]
    \centering
    \includegraphics[width=0.90\textwidth]{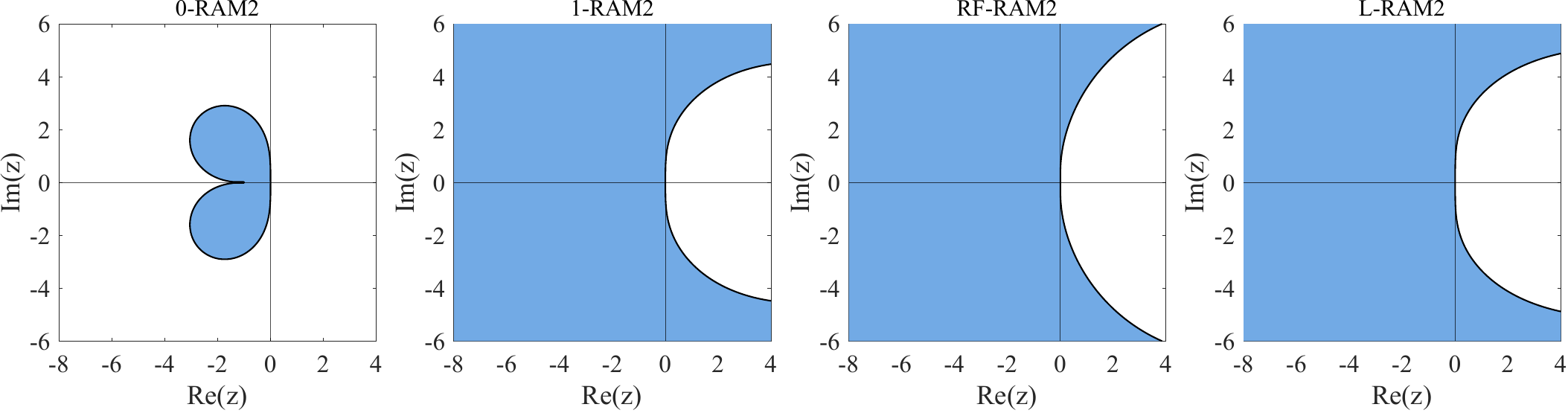}
    \caption{Mean-square stability regions for the RAM2 schemes.}
    \label{fig:MS_RAM2}
\end{figure}

Figure~\ref{fig:MS_RAM2} compares the mean-square stability regions of the RAM2 members. The choices \(\mu\equiv1\), \(\mu=\mu_2^{\mathrm{RF}}\), and \(\mu=\mu_L\) all satisfy \(\mu(\tau)\ge\tau\), and their mean-square stability regions contain the whole open left half-plane.

\subsection{Stable extensions of RAM1: $s = 1$}
\label{subsec:RF_RAM1}
%In this section, we apply the repeated-factor construction to RAM1 with $s = 1$, giving a mean-square L-stable method that damps stiff modes uniformly in the random node. For \(s=1\), the AM interpolant is the constant \(f_{n+1}\), and \eqref{eq:RAM_damped_form} reduces to the following scheme.
We next turn to RAM1, the randomized Adams--Moulton method with \(s=1\). For this case, we detect an interesting finding that the previous repeated-factor construction also gives a mean-square L-stable method. Since the AM interpolant is simply the constant \(f_{n+1}\),
\eqref{eq:RAM_damped_form} reduces to the following scheme.
\Needspace{5\baselineskip}
\noindent\textbullet\ \textbf{\(\mu\)-RAM1 scheme:}
\begin{equation}
\label{eq:mu-RAM1}
\begin{aligned}
    \hat y_n^{\tau,\mu}&=y_n+\tau_{n+1}hf_{n+1}
    +\mu(\tau_{n+1})\big(y_{n+1}-y_n-hf_{n+1}\big),\\
    y_{n+1}&=y_n+hf(t_n^\tau,\hat y_n^{\tau,\mu}),
\end{aligned}
\end{equation}
where the damping term is a multiple of the backward Euler residual. As in Section~\ref{subsec:RF_RAM2}, we apply \eqref{eq:mu-RAM1} to \(y'(t)=By(t)+g(t)\). For \(\tau=\tau_{n+1}\), we require the coefficient matrix for \(y_{n+1}\) to take the form
\[
    I-\mu(\tau)hB+\big(\mu(\tau)-\tau\big)h^2B^2
    =\big(I-\alpha(\tau)hB\big)^2.
\]
Comparing coefficients and taking the larger root for \(\alpha(\tau)\), we obtain solutions $\mu_1^{\mathrm{RF}}$ and $\alpha_1$, given by
\begin{equation}
\label{eq:RF_RAM1_parameter}
    \mu_1^{\mathrm{RF}}(\tau):=2+2\sqrt{1-\tau},\qquad
    \alpha_1(\tau):=1+\sqrt{1-\tau},\qquad \tau\in[0,1].
\end{equation}
Substitution into \eqref{eq:mu-RAM1} yields the following scheme.
\Needspace{5\baselineskip}
\noindent\textbullet\ \textbf{RF-RAM1 scheme:}
\begin{equation}
\label{eq:RF_RAM1_scheme}
\begin{aligned}
    \hat y_n^{\tau,\mu}&=2\alpha_1(\tau_{n+1})\big(y_{n+1}-y_n\big)+y_n-\alpha_1^2(\tau_{n+1})hf_{n+1},\\
    y_{n+1}&=y_n+hf(t_n^\tau,\hat y_n^{\tau,\mu}).
\end{aligned}
\end{equation}
%The repeated factor permits the same matrix reuse as RF-RAM2 for constant-coefficient linear systems and simplified Newton corrections; see Section~\ref{subsec:RF_RAM2}.

Since \(2\le\mu_1^{\mathrm{RF}}(\tau)\le4\), Lemma~\ref{lem:well_defined} applies. Under Assumptions~\ref{ass:Lipschitz} and \ref{ass:Holder_data} with \(m=0\), we can take \(s=1\) in Theorem~\ref{thm:Holder_multistep} to obtain
\[
    \Big\|\max_{n\in[N_h]_0}|y(t_n)-y_n|\Big\|_{L^p(\Omega)}
    \le Ch^{\gamma+\frac12},\qquad p\in[1,\infty),
\]
for sufficiently small \(h\), where \(C\) is independent of \(h\). Applying \eqref{eq:RF_RAM1_scheme} to the scalar test equation, we obtain the amplification factor
\begin{equation}
\label{eq:RF_RAM1_R}
    R_1^{\mathrm{RF}}(z,\tau)=\tfrac{1+\big(1-2\alpha_1(\tau)\big)z}{\big(1-\alpha_1(\tau)z\big)^2}.
\end{equation}
\begin{proposition}[Mean-square L-stability and uniform stiff decay]
\label{pro:RF_RAM1_stability}
The RF-RAM1 scheme \eqref{eq:RF_RAM1_scheme} is mean-square L-stable, with stiff decay uniform in the random node:
\begin{equation}
\label{eq:RF_RAM1_stiff_decay}
    \lim_{\substack{|z|\to\infty\\\operatorname{Re}z\le0}}
    \sup_{\tau\in[0,1]}|R_1^{\mathrm{RF}}(z,\tau)|=0.
\end{equation}
\end{proposition}
\begin{proof}
Recall that \(\tau=2\alpha_1(\tau)-\alpha_1^2(\tau)\). We first examine mean-square stability on the imaginary axis.
Clearly, \(R_1^{\mathrm{RF}}(0,\tau)=1\).
For \(z=ib\) with \(b\in\mathbb R\setminus\{0\}\), a direct calculation yields
\[
\begin{aligned}
    1-\mathbb E|R_1^{\mathrm{RF}}(ib,\tau_1)|^2
    ={}&b^2\int_0^1\frac{2\tau-1}{\big(1+\alpha_1(\tau)^2b^2\big)^2}\,\mathrm d\tau+b^4\int_0^1\frac{\alpha_1(\tau)^4}{\big(1+\alpha_1(\tau)^2b^2\big)^2}\,\mathrm d\tau.
\end{aligned}
\]
Since \(\alpha_1(\tau)=1+\sqrt{1-\tau}\) is decreasing in \(\tau\), the composition \(w(\tau):=\big(1+\alpha_1(\tau)^2b^2\big)^{-2}\) is increasing. Thus
\[
    \int_0^1(2\tau-1)w(\tau)\,\mathrm d\tau
    =\int_{1/2}^1(2\tau-1)\big(w(\tau)-w(1-\tau)\big)\,\mathrm d\tau\ge0.
\]
The second integral is strictly positive. Thus \(\mathbb E|R_1^{\mathrm{RF}}(ib,\tau_1)|^2<1\) for \(b\ne0\).

For \(\operatorname{Re}z\le0\), the bound \(1\le\alpha_1(\tau)\le2\) yields
\[
    |1-\alpha_1(\tau)z|^2=1-2\alpha_1(\tau)\operatorname{Re}z+\alpha_1^2(\tau)|z|^2\ge1+|z|^2.
\]
Consequently,
\begin{equation}
\label{eq:RF_RAM1_uniform_bound}
    \sup_{\tau\in[0,1]}|R_1^{\mathrm{RF}}(z,\tau)|\le\tfrac{1+3|z|}{1+|z|^2},
\end{equation}
which establishes \eqref{eq:RF_RAM1_stiff_decay}.

All poles of \(R_1^{\mathrm{RF}}\) lie on the positive real axis. Hence
\[
    U(z):=\int_0^1|R_1^{\mathrm{RF}}(z,\tau)|^2\,\mathrm d\tau
\]
is continuous on the closed left half-plane and subharmonic in its interior. We have \(U(ib)\le1\) and, by \eqref{eq:RF_RAM1_uniform_bound}, \(U(z)\to0\) uniformly at infinity. Applying the maximum principle on sufficiently large left half-disks yields \(U(z)\le1\). Since \(U\) is nonconstant, the strong maximum principle implies
\[
    \mathbb E|R_1^{\mathrm{RF}}(z,\tau_1)|^2<1,\qquad z\in\mathbb C_-.
\]
Together with \eqref{eq:RF_RAM1_stiff_decay}, this establishes mean-square L-stability.
\end{proof}

\begin{figure}[htbp]
    \centering
    \includegraphics[width=0.90\textwidth]{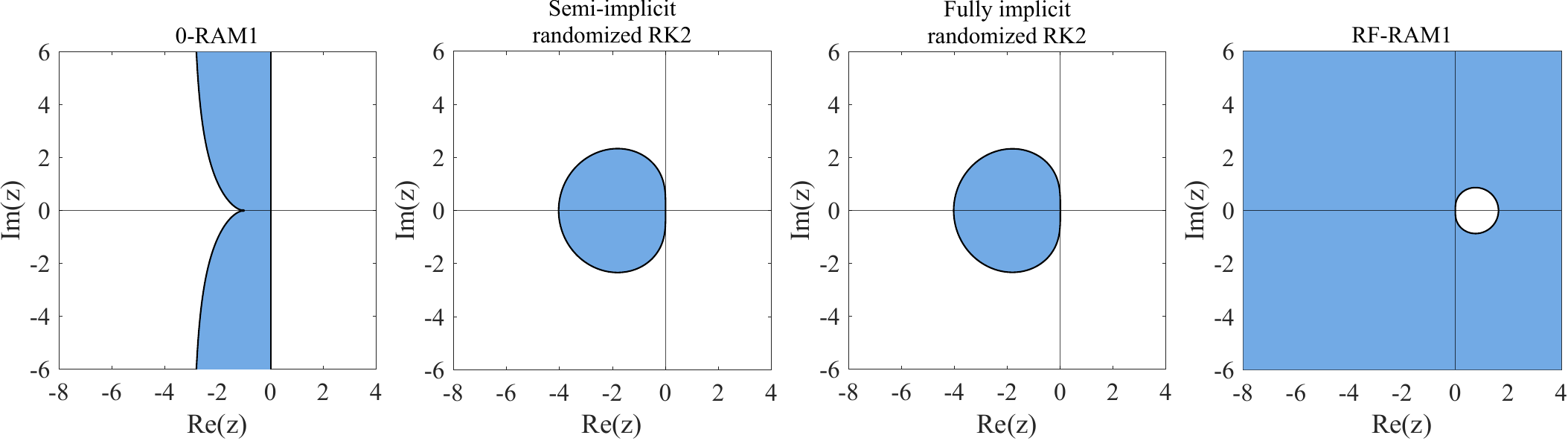}
    \caption{Mean-square stability regions for \(0\)-RAM1, the implicit randomized RK2 methods and RF-RAM1.}
    \label{fig:MS_RAM1}
\end{figure}

For comparison, recall the randomized semi-implicit and fully implicit RK2 methods in~\cite{BochacikPrzybylowiczStepien2025}:
\begin{equation}
    \label{eq:IMR-RK2}
    \begin{aligned}
\text{Randomized semi-implicit RK2:}\quad
&y_{n+1}=y_n+h f(t_n^\tau,y_{n}^{\tau}),\quad
y_{n}^{\tau}:=y_n+\tau_{n+1}h f(t_n^\tau,y_{n}^{\tau}).\\
\text{Randomized fully implicit RK2:}\quad
&y_{n+1}=y_n+h f\bigl(t_n^\tau,\,(1-\tau_{n+1})y_n+\tau_{n+1}y_{n+1}\bigr).
\end{aligned}
\end{equation}
Eliminating the intermediate value shows that the two formulations are equivalent. Their mean-square stability regions therefore coincide. Figure~\ref{fig:MS_RAM1} compares these regions with those of RAM1. Here \(0\)-RAM1 denotes the \(\mu\)-RAM1 scheme with \(\mu\equiv0\), which is the 1-RAM-AM scheme. Among the four methods, only RF-RAM1 has an excellent mean-square stability region that contains the whole open left half-plane.

\FloatBarrier
\section{Numerical experiments}
\label{sec:numerical_experiments}
%Convergence is first examined on a non-stiff scalar problem. The stabilized methods are subsequently compared on a stiff scalar equation and on a spatially discretized Maxwell--Debye system. 
%
In this section, we perform numerical experiments on several examples to confirm the theoretical findings. For each example, \(N\) denotes the number of time steps, \(y_n\) denotes the numerical solution at \(t_n\), and \(y_n^{(r)}\) its \(r\)-th realization among \(M\) independent paths.

\subsection{Example $1$: a non-stiff linear scalar ODE}
To verify the \(s+\frac12\) convergence rates for \(s=1,2,3\), consider the following linear non-autonomous ODE
\[
y'(t)= \lambda y(t)+g(t), \qquad t\in[0,1].
\]
With \(\lambda=-0.5\), the exact solution is prescribed as
\[
y(t)=1+0.3 \mathrm{e}^{-0.8 t}+0.2 \sin (2 \pi t)+0.1 \cos (5 \pi t),
\qquad t\in[0,1].
\]
The forcing is \(g(t):=y'(t)-\lambda y(t)\), and the initial value is \(y_0:=y(0)\). The vector field is smooth and globally Lipschitz in the state variable.
Along a single sample path, the maximum error \(\max_{0\le n\le N}|y_n-y(t_n)|\) on \([0,1]\) is recorded. To examine its average behavior, we also evaluate its \(L^1(\Omega)\)-norm,
\[
    \Big\|\max_{0\le n\le N}|y_n-y(t_n)|\Big\|_{L^1(\Omega)}
    =\mathbb E\Big[\max_{0\le n\le N}|y_n-y(t_n)|\Big],
\]
which is approximated by the sample mean over \(M=100\) independent trials.

Two groups of schemes are tested. The first group consists of the explicit randomized schemes 1-RAB-AB, 2-RAB-AB and 3-RAB-AB, together with the deterministic AB2 and AB3 methods. The second group consists of the implicit randomized schemes 1-RAM-AM, 2-RAM-AM and 3-RAM-AM, together with the deterministic AM2 and AM3 methods. A third-order Runge--Kutta method is used to supply starting values with errors \(O(h^4)\).

\begin{figure}[!htbp]
	\centering
	\begin{subfigure}[t]{0.44\textwidth}
		\centering
		\includegraphics[width=\textwidth]{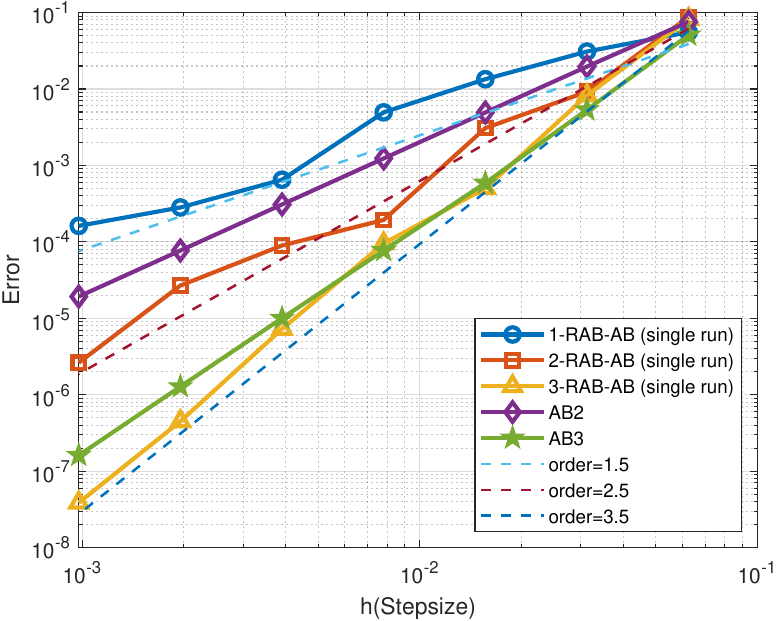}
		\label{fig:RAB_once}
	\end{subfigure}
	\hspace{0.03\textwidth}
	\begin{subfigure}[t]{0.44\textwidth}
		\centering
		\includegraphics[width=\textwidth]{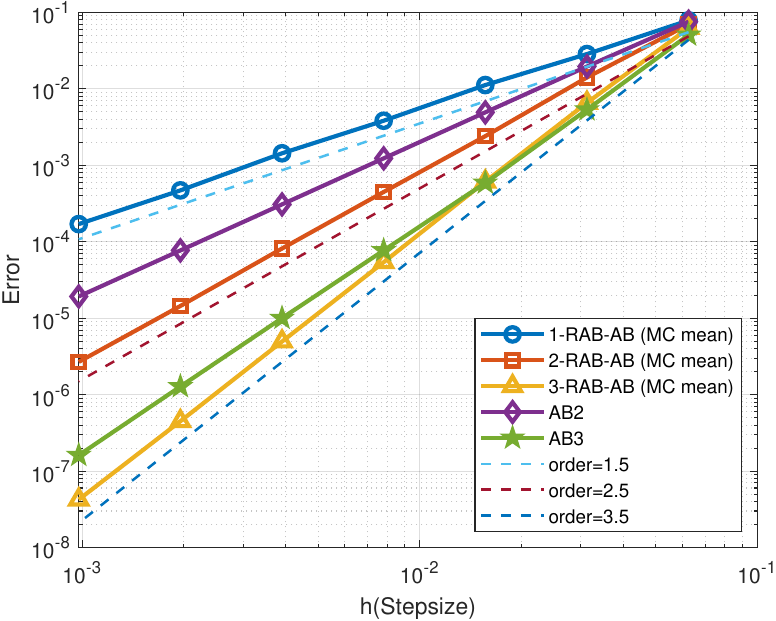}
		\label{fig:RAB_avg100}
	\end{subfigure}
	\caption{Convergence of the explicit schemes: single-realization maximum errors (left) and sample-averaged maximum errors (right).}
	\label{fig:RAB_process}
\end{figure}

\begin{figure}[!htbp]
	\centering
	\begin{subfigure}[t]{0.44\textwidth}
		\centering
		\includegraphics[width=\textwidth]{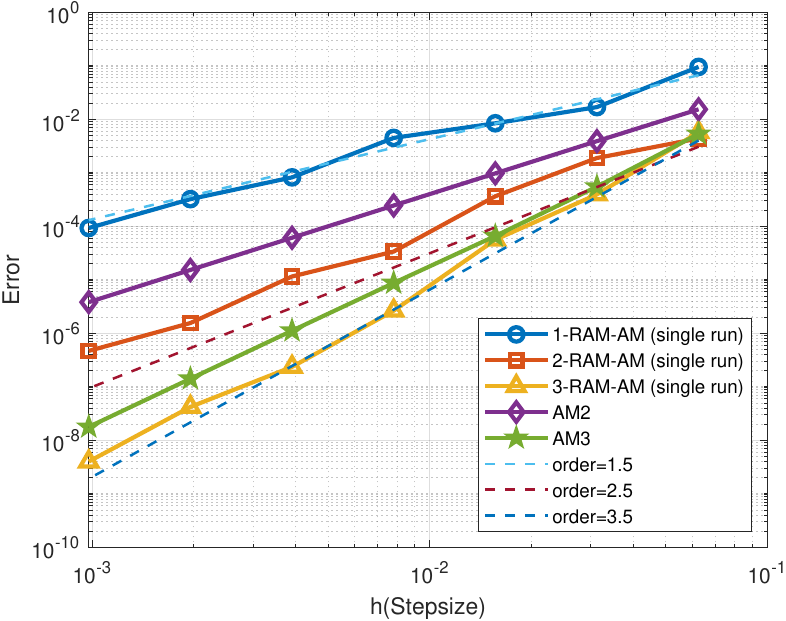}
		\label{fig:RAM_once}
	\end{subfigure}
	\hspace{0.03\textwidth}
	\begin{subfigure}[t]{0.44\textwidth}
		\centering
		\includegraphics[width=\textwidth]{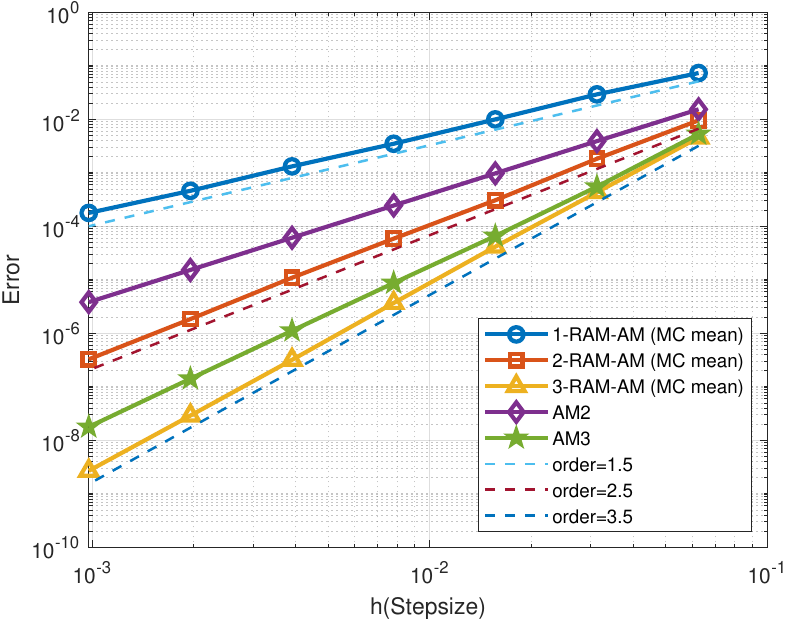}
		\label{fig:RAM_avg100}
	\end{subfigure}
	\caption{Convergence of the implicit schemes: single-realization maximum errors (left) and sample-averaged maximum errors (right).}
	\label{fig:RAM_process}
\end{figure}

For step sizes \(h=2^{-i}\) (\(i=4,5,\dots,10\)), Figures~\ref{fig:RAB_process} and \ref{fig:RAM_process} present the single-trial and sample-averaged errors for the explicit and implicit schemes, respectively. The observed slopes are consistent with the theoretical convergence orders.

\subsection{Example $2$: a stiff linear scalar ODE}
Consider the Prothero--Robinson problem \cite{prothero1974stability}
\[
    y'(t)=\lambda\big(y(t)-\cos t\big)-\sin t,\qquad y(0)=1,
\]
whose exact solution is \(y(t)=\cos t\). We take \(\lambda=-100\), \(t\in[0,100]\) and \(h\in\{1/2,1/4,1/8\}\). The RAM2 schemes tested are \(0\)-RAM2, \(1\)-RAM2, RF-RAM2 and L-RAM2, where \(0\)-RAM2 and \(1\)-RAM2 denote the constant choices \(\mu\equiv0\) and \(\mu\equiv1\), respectively. The former coincides with the undamped 2-RAM-AM scheme. We also include RF-RAM1, AM1, AM2, the randomized fully implicit RK2 method (IMR-RK2) and the randomized SDIRK method of \cite{EisenmannJansKrusePodhaisky2026}.
The randomized SDIRK method employed here and in the next experiment is specified by
\begin{equation}
\label{eq:SDIRK_comparison}
    \begin{array}{c|cc}
        \xi_{n+1} & \xi_{n+1} & 0\\
        1-\xi_{n+1} & 1-2\xi_{n+1} & \xi_{n+1}\\
        \hline
        &1/2&1/2
    \end{array},\qquad \xi_{n+1}\sim\mathcal U(1/2,1).
\end{equation}
We draw the nodes independently at each time step. For a given step size, all randomized methods use the same uniform samples, with \(\xi_{n+1}=(1+\tau_{n+1})/2\) for SDIRK. Over \(M=128\) independent paths we compute the root-mean-square (RMS) maximum error
\begin{equation}
\label{eq:experiment_RMS_max}
    E_{\max}:=\Big(\frac1M\sum_{r=1}^M\max_{0\le n\le N}|y_n^{(r)}-y(t_n)|^2\Big)^{1/2}.
\end{equation}

\begin{figure}[!htbp]
    \centering
    \includegraphics[width=\textwidth]{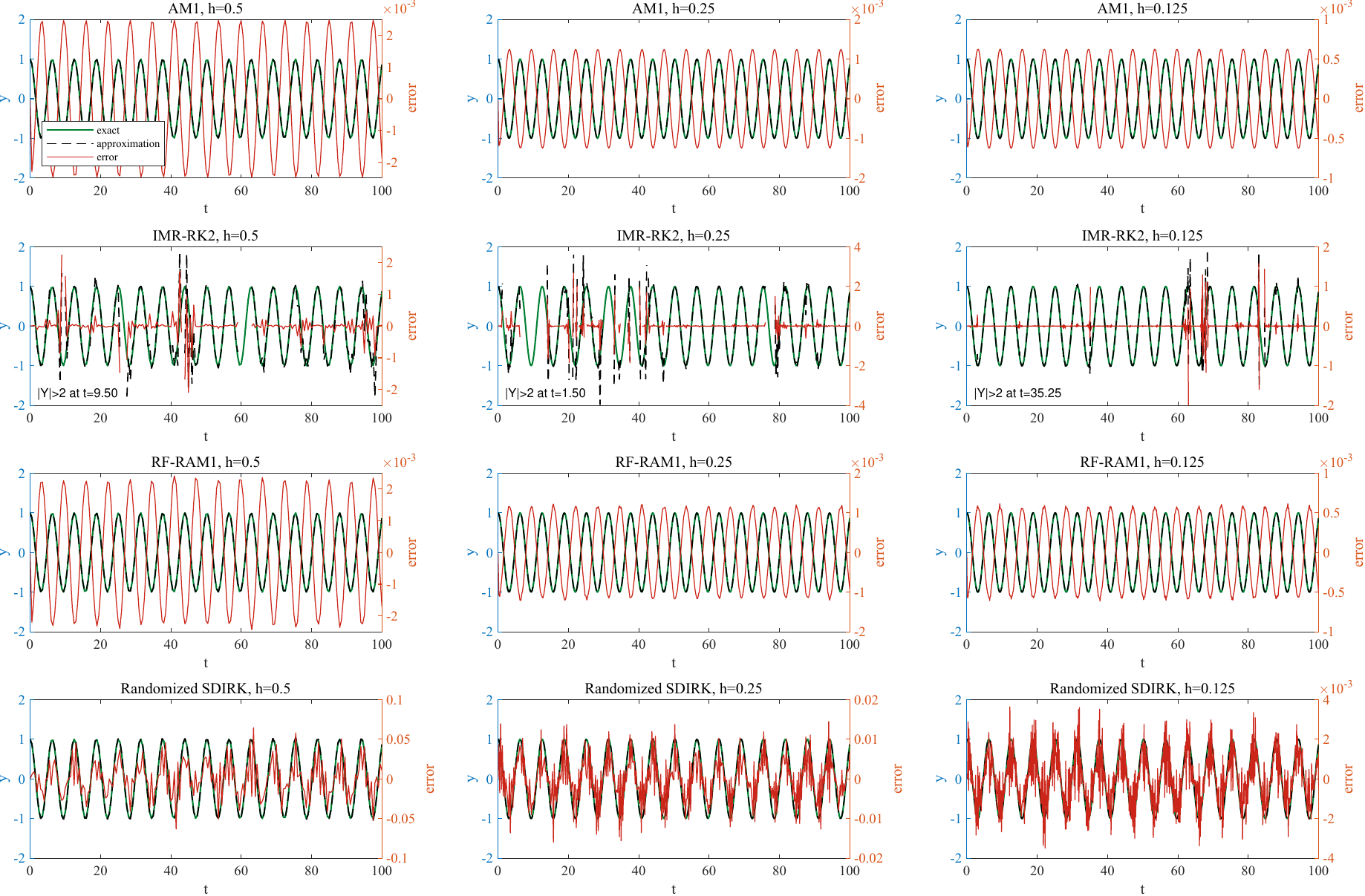}
    \caption{Trajectories for the Prothero--Robinson problem: AM1, IMR-RK2, RF-RAM1 and randomized SDIRK, with \(h=1/2,1/4,1/8\) from left to right.}
    \label{fig:RAM1_stab}
\end{figure}

\begin{figure}[!htbp]
    \centering
    \includegraphics[width=\textwidth]{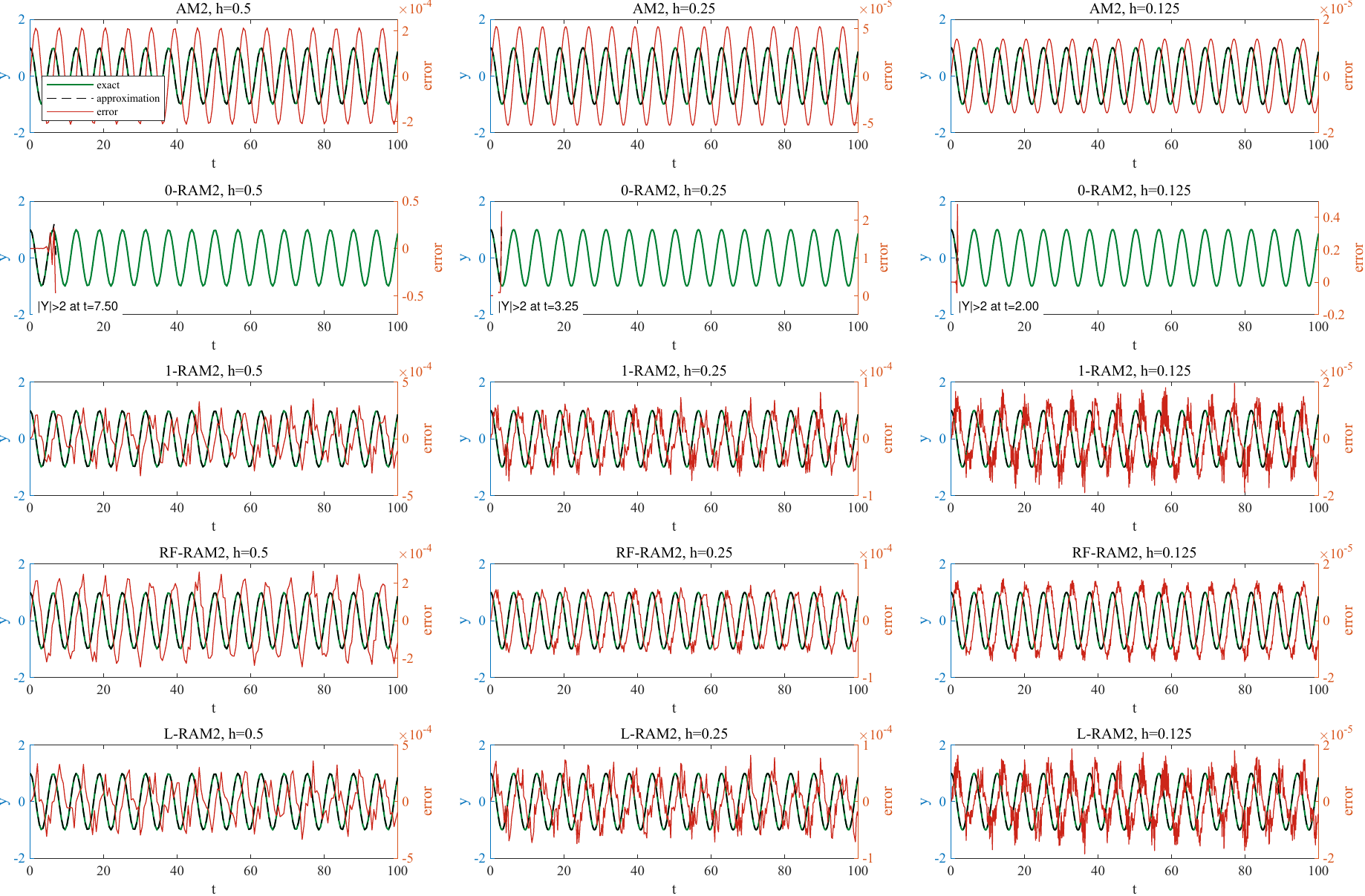}
    \caption{Trajectories for the Prothero--Robinson problem: AM2 and the RAM2 schemes, with \(h=1/2,1/4,1/8\) from left to right.}
    \label{fig:RAM2_stab}
\end{figure}

Figures~\ref{fig:RAM1_stab} and \ref{fig:RAM2_stab} display a single realization from this common sample set. In these plots, the green curve is the exact solution, the dashed black curve is the numerical approximation, and the red curve is the signed error. Values with \(|y_n|>2\) are omitted from the displayed curves, and their first occurrence is marked. The errors in Table~\ref{tab:PR_max_error} are computed from all values without this display cutoff.

The undamped \(0\)-RAM2 method exhibits rapid amplification, and IMR-RK2 produces large random spikes. For RF-RAM1 and the three stabilized RAM2 methods, the RMS maximum errors in Table~\ref{tab:PR_max_error} remain small at all three step sizes.

\begin{table}[!htbp]
    \centering
    \caption{RMS maximum errors for the Prothero--Robinson problem.}
    \label{tab:PR_max_error}
    \begin{tabular}{lccc}
\toprule
Method & $h=1/2$ & $h=1/4$ & $h=1/8$ \\
\midrule
AM1 & 2.477e-03 & 1.246e-03 & 6.243e-04 \\
IMR-RK2 & 1.788e+20 & 3.054e+10 & 1.826e+04 \\
RF-RAM1 & 2.428e-03 & 1.222e-03 & 6.128e-04 \\
AM2 & 2.137e-04 & 5.244e-05 & 1.304e-05 \\
0-RAM2 & 1.689e+120 & 1.529e+205 & 1.264e+304 \\
1-RAM2 & 3.369e-04 & 8.332e-05 & 1.960e-05 \\
RF-RAM2 & 2.579e-04 & 6.463e-05 & 1.555e-05 \\
L-RAM2 & 3.503e-04 & 8.315e-05 & 1.928e-05 \\
Randomized SDIRK & 6.404e-02 & 1.660e-02 & 3.855e-03 \\
\bottomrule
\end{tabular}
\end{table}

\FloatBarrier
\subsection{Example $3$: the Maxwell--Debye system}
\label{subsec:maxwell_experiment}
We consider the one-dimensional Maxwell--Debye system \cite{BidegarayFesquet2008}
\begin{equation}
\label{eq:PDE_experiment}
\begin{aligned}
    \partial_tE+\partial_xH+\partial_tP&=b(x)q(t),\\
    \partial_tH+\partial_xE&=0,\\
    \delta\partial_tP+P&=\chi(x)E,
\end{aligned}
\end{equation}
on \(0<x<1\), with periodic boundary conditions. Here \(E\), \(H\) and \(P\) denote the electric field, magnetic field and polarization, respectively. The coefficient \(\chi>0\) is the electric susceptibility, and \(\delta>0\) is the relaxation time. The functions \(b\) and \(q\) specify the spatial profile and temporal amplitude of the source. The test uses a layered medium and a localized source,
\[
    \chi(x):=\begin{cases}3,&1/2\le x<3/4,\\1,&\text{otherwise},\end{cases}
    \qquad b(x):=5\mathrm{e}^{10(\cos(2\pi(x-0.7))-1)}.
\]
With the spatial grid fixed, we first vary the regularity of \(q\) to test temporal convergence, and then switch off the source to examine how the methods damp a fast initial layer.

For the spatial discretization, let
\[
J=96,\qquad \Delta x=1/J,\qquad x_j=j\Delta x,\quad 0\le j<J.
\]
The unknowns \(E\) and \(P\) are placed at \(x_j\), while \(H\) is staggered at \(x_j+\Delta x/2\). With periodic indexing, define
\[
(Gv)_j:=\frac{v_{j+1}-v_j}{\Delta x},\quad v\in\mathbb R^J,
\qquad C:=\operatorname{diag}\big(\chi(x_0),\ldots,\chi(x_{J-1})\big).
\]
This discretization gives
\begin{equation}
\label{eq:Maxwell_semidiscrete}
    U'(t)=B_{\Delta x,\delta}U(t)+b_{\Delta x}q(t),\qquad
    B_{\Delta x,\delta}:=\begin{pmatrix}
        -C/\delta&G^\top&I/\delta\\
        -G&0&0\\
        C/\delta&0&-I/\delta
    \end{pmatrix},
\end{equation}
where \(I\) is the \(J\times J\) identity matrix and
\[
\begin{aligned}
U&=(\boldsymbol E^\top,\boldsymbol H^\top,\boldsymbol P^\top)^\top\in\mathbb R^{3J},\\
b_{\Delta x}&:=(\boldsymbol b^\top,\boldsymbol 0^\top,\boldsymbol 0^\top)^\top,
\qquad \boldsymbol b:=(b(x_j))_{j=0}^{J-1}\in\mathbb R^J.
\end{aligned}
\]
The first block row in \eqref{eq:Maxwell_semidiscrete} follows by substituting the polarization equation into the electric-field equation, with \(G^\top\boldsymbol H\) approximating \(-\partial_xH\) at \(x_j\).
For a fixed spatial grid and \(\delta>0\), this vector field is globally Lipschitz in \(U\). We can therefore vary the regularity in time simply by changing \(q\).

For \(V=(V_E^\top,V_H^\top,V_P^\top)^\top\), with \(V_E,V_H,V_P\in\mathbb R^J\), define the discrete energy norm
\[
    \|V\|_{\mathcal E}:=\Big(\Delta x\sum_{j=0}^{J-1}
    \big(|V_{E,j}|^2+|V_{H,j}|^2+|V_{P,j}|^2/\chi(x_j)\big)\Big)^{1/2}.
\]
To compute \(E_{\max}\) in \eqref{eq:experiment_RMS_max}, the numerical solution \(y_n\) is compared with the semidiscrete reference solution \(U(t_n)\) in the energy norm \(\|\cdot\|_{\mathcal E}\), where \(U(t)\) is evaluated via the matrix exponential and the variation-of-constants formula.

\begin{figure}[!htb]
    \centering
    \begin{subfigure}[t]{0.49\textwidth}
        \centering
        \includegraphics[width=\textwidth]{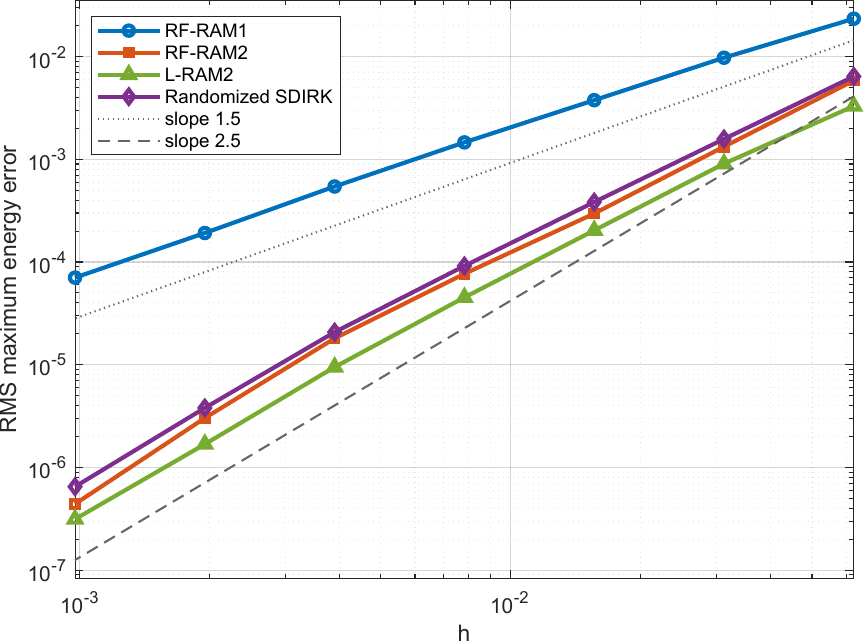}
        \caption{The forcing \eqref{eq:PDE_rough_forcing}.}
        \label{fig:PDE_convergence_sobolev}
    \end{subfigure}\hfill
    \begin{subfigure}[t]{0.49\textwidth}
        \centering
        \includegraphics[width=\textwidth]{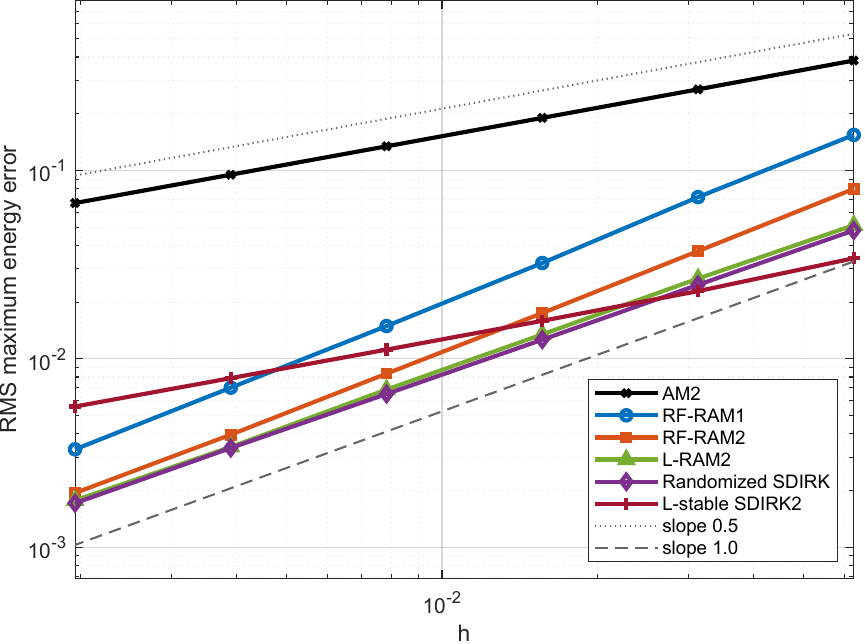}
        \caption{The multiscale forcing \eqref{eq:PDE_multiscale_forcing}.}
        \label{fig:PDE_convergence_holder}
    \end{subfigure}
    \caption{Temporal convergence for the Maxwell--Debye system under Sobolev (left) and H\"older (right) regularity.}
    \label{fig:PDE_convergence}
\end{figure}

We first set \(\delta=0.1\), \(U(0)=0\) and
\begin{equation}
\label{eq:PDE_rough_forcing}
    q(t):=\mathrm{e}^{-t}+\frac12|t-t_*|^{7/4},\qquad t_*:=\frac{\sqrt2}{4},\quad 0\le t\le1.
\end{equation}
Its second weak derivative belongs to \(L^2(0,1)\) and is unbounded at \(t_*\). Consequently, Assumption~\ref{ass:Smoothness} holds with \(s=2\), and Assumption~\ref{ass:Holder_data} holds with \(m=0\) and \(\gamma=1\). Splitting the reference convolution at \(t_*\) allows adaptive quadrature to be applied accurately on each subinterval. With \(M=128\) paths and \(h=2^{-i}\), \(i=4,\dots,10\), the empirical convergence order is close to \(1.5\) for RF-RAM1 and close to \(2.5\) for the RAM2 methods and randomized SDIRK (Figure~\ref{fig:PDE_convergence_sobolev}).

What happens when the forcing is rougher in time? Keeping \(\delta=0.1\) and \(U(0)=0\), we now take the multiscale forcing
\begin{equation}
\label{eq:PDE_multiscale_forcing}
    q_\gamma(t):=\sum_{j=0}^{\infty}2^{-\gamma j}\cos(2\pi\,2^j t),\qquad \gamma=\frac12.
\end{equation}
Splitting the series at \(2^j|t-r|\approx1\) and estimating the low- and high-frequency terms separately yields
\[
|q_\gamma(t)-q_\gamma(r)|\le\mathcal K|t-r|^\gamma.
\]
On the other hand, its Fourier coefficients imply \(q_\gamma\notin W^{1,2}(0,1)\). Assumption~\ref{ass:Holder_data} therefore applies with \(m=0\).

In the computations, the series is truncated at \(j=36\), with the uniform forcing tail bounded by \(\sum_{j=37}^{\infty}2^{-j/2}<9.3\times10^{-6}\). For this forcing, each harmonic contribution to the reference solution can be evaluated analytically. The test uses \(M=256\) paths and step sizes \(h=2^{-i}\) (\(i=4,\dots,9\)), sharing common random samples across all randomized methods.

Alongside AM2, the comparison includes the two-stage L-stable SDIRK method
\[
    \begin{array}{c|cc}
        a&a&0\\
        1&1-a&a\\
        \hline
        &1-a&a
    \end{array},\qquad a:=1-\frac1{\sqrt2},
\]
denoted by L-stable SDIRK2. Figure~\ref{fig:PDE_convergence_holder} displays orders close to \(1/2\) for these deterministic methods and to \(1\) for the randomized methods. On the tested dyadic grids, random sampling prevents the coherent accumulation of unresolved temporal modes and yields the half-order gain under H\"older regularity.

To test how well the methods damp the initial layer, we set \(q=0\), \(\delta=10^{-4}\) and assign the initial fields
\[
    E(0,x)=\mathrm{e}^{6(\cos(2\pi(x-0.2))-1)},\qquad H(0,x)=P(0,x)=0.
\]
The initial polarization is out of equilibrium, producing a fast relaxation layer followed by wave propagation. The simulation runs on \(0\le t\le1/8\) with \(h=1/64\) and \(M=2048\) paths, against the reference solution \(U(t)=\mathrm{e}^{tB_{\Delta x,\delta}}U(0)\).

\begin{figure}[!htb]
    \centering
    \includegraphics[width=\textwidth]{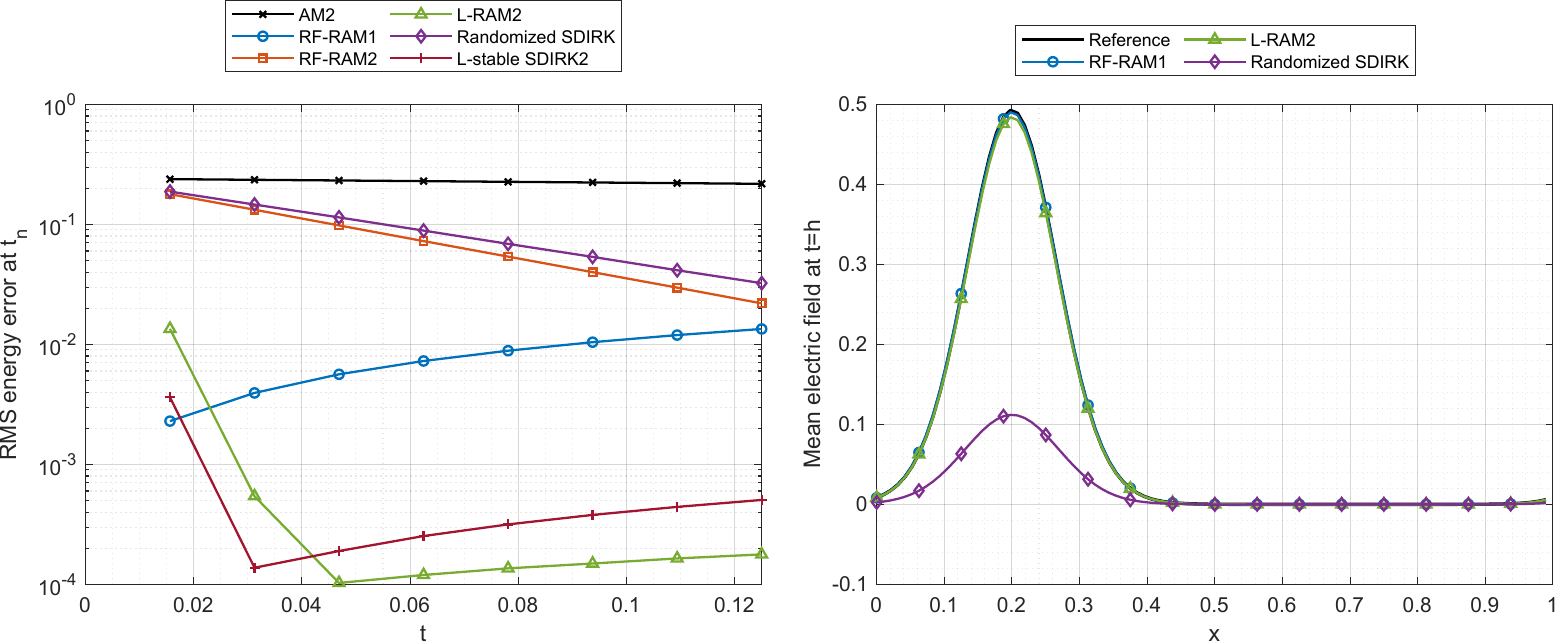}
    \caption{The Maxwell--Debye initial layer: RMS energy error (left) and mean electric field at \(t=h\) (right).}
    \label{fig:PDE_initial_layer}
\end{figure}

At each \(t_n\), the RMS energy error is estimated by
\[
    \Big(\frac1M\sum_{r=1}^M\|y_n^{(r)}-U(t_n)\|_{\mathcal E}^2\Big)^{1/2}.
\]
To measure the relaxation error, define
\[
\mathcal PV:=V_P-CV_E,\qquad
\|v\|_{\chi^{-1}}:=\Big(\Delta x\sum_{j=0}^{J-1}\frac{|v_j|^2}{\chi(x_j)}\Big)^{1/2},
\quad v\in\mathbb R^J.
\]
Normalizing by the initial departure from equilibrium gives the RMS relaxation error
\begin{equation}
\label{eq:Maxwell_relaxation_error}
    Q_n:=\frac{\big(\mathbb E\|\mathcal P(y_n-U(t_n))\|_{\chi^{-1}}^2\big)^{1/2}}
    {\|\mathcal PU(0)\|_{\chi^{-1}}}.
\end{equation}
The expectation in \eqref{eq:Maxwell_relaxation_error} is estimated from the same \(M=2048\) paths, and the electric field at \(t=h\) is averaged over these paths at each grid point \(x_j\).
Figure~\ref{fig:PDE_initial_layer} shows that RF-RAM1 and L-RAM2 recover the electric-field amplitude after the fast relaxation layer and substantially reduce the solution error compared with RF-RAM2 and randomized SDIRK. Among the methods in Table~\ref{tab:PDE_initial_layer}, RF-RAM1 gives the smallest relaxation error at the first step.

\begin{table}[!htbp]
    \centering
    \caption{Maximum solution errors and first-step relaxation errors for the Maxwell--Debye initial layer.}
    \label{tab:PDE_initial_layer}
    \begin{tabular}{lcc}
\toprule
Method & $E_{\max}$ & $Q_1$ \\
\midrule
AM2 & $2.382\times10^{-1}$ & $9.873\times10^{-1}$ \\
RF-RAM1 & $1.344\times10^{-2}$ & $2.695\times10^{-3}$ \\
RF-RAM2 & $1.786\times10^{-1}$ & $7.402\times10^{-1}$ \\
L-RAM2 & $1.348\times10^{-2}$ & $5.588\times10^{-2}$ \\
Randomized SDIRK & $1.875\times10^{-1}$ & $7.772\times10^{-1}$ \\
L-stable SDIRK2 & $3.620\times10^{-3}$ & $1.500\times10^{-2}$ \\
\bottomrule
\end{tabular}
\end{table}

\begin{figure}[!htb]
    \centering
    \includegraphics[width=0.5\textwidth]{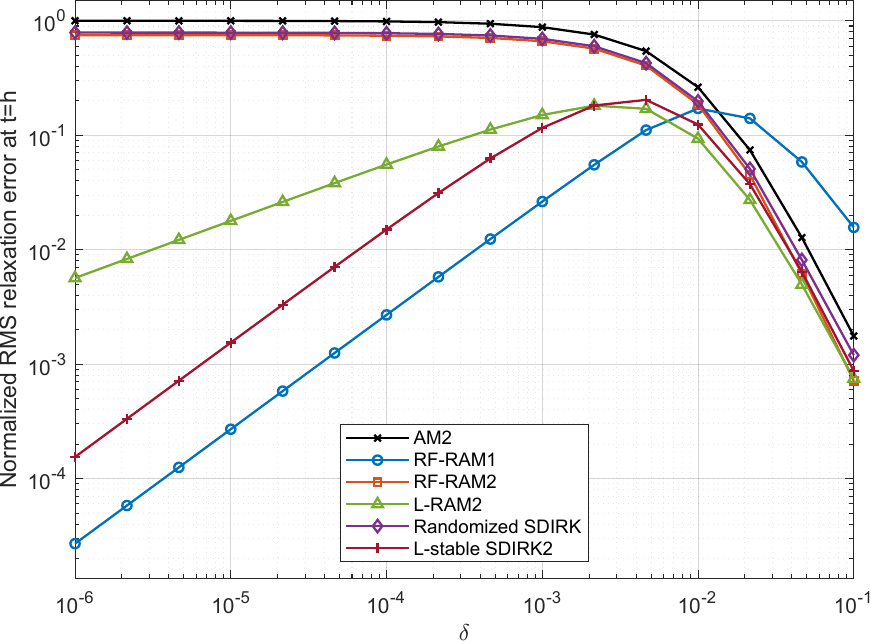}
    \caption{First-step relaxation error \(Q_1\) versus \(\delta\) with \(h=1/64\).}
    \label{fig:PDE_relaxation}
\end{figure}

\begingroup
\clubpenalty=10000
\widowpenalty=10000
Finally, we fix \(h=1/64\) and vary \(\delta\) from \(10^{-6}\) to \(10^{-1}\) to see how the first-step error \(Q_1\) depends on the relaxation time for the same initial fields (Figure~\ref{fig:PDE_relaxation}). Since the initial value is deterministic, \(y_1\) depends only on \(\tau_1\sim\mathcal U(0,1)\). The expectation in \(Q_1\) is therefore an integral over \((0,1)\), which is approximated by a 1024-point Gauss--Legendre rule. For small \(\delta\), the RF-RAM1 and L-RAM2 curves decrease towards zero as the relaxation becomes faster, while AM2, RF-RAM2 and randomized SDIRK retain a substantial relaxation error. This is consistent with the mean-square L-stability of RF-RAM1 and L-RAM2 and the uniform stiff decay of RF-RAM1.
\par
\endgroup

\FloatBarrier
\section{Conclusion}
\label{sec:conclusion}
%In this paper, we have presented a systematic framework for the construction and unified convergence analysis of explicit and implicit randomized Adams methods with arbitrary interpolation orders. Under the same temporal regularity assumptions, both families improve upon the corresponding deterministic Adams methods by $\frac{1}{2}$ order of convergence.
%Furthermore, we have shown that the stability of the implicit methods can be improved without sacrificing their convergence orders. In particular, we have established uniform pathwise A-stability for a class of implicit schemes with two interpolation nodes and obtained mean-square L-stable schemes with both one and two interpolation nodes. Numerical experiments corroborate the theoretical findings. For future work, it would be interesting to extend the analysis to partial differential equations with low temporal regularity.
In this work, we propose explicit and implicit randomized Adams methods of arbitrary interpolation order, which attain a convergence order $\frac{1}{2}$ higher than that of the corresponding deterministic Adams methods under the same temporal regularity assumptions. This improvement is particularly significant for ODEs with low temporal regularity. Furthermore, we identify a class of uniformly pathwise A-stable implicit schemes and construct mean-square L-stable schemes within the proposed method framework. Numerical experiments corroborate the theoretical findings. For future work, it would be interesting to extend the randomization strategy to numerical methods for partial differential equations with low temporal regularity.
\section*{Funding Declaration}
PZ and JZ are grateful to the National Natural Science Foundation of China for funding this work through project No. 12571438. 
XW is grateful to the National Natural Science Foundation of China for funding this work through projects No. 12471394 and No. 12371417.
\bibliographystyle{siam}
\bibliography{references} 
\end{document}